\documentclass[11pt,twoside]{article}
\usepackage[normalem]{ulem}
\usepackage{amsmath,amssymb,amsthm,mathrsfs,color,times,textcomp,sectsty,verbatim}
\usepackage[colorlinks=true]{hyperref}
\hypersetup{urlcolor=blue, citecolor=red, linkcolor=blue}
\usepackage{authblk}

\theoremstyle{plain}
\newtheorem{thm}{Theorem}[section]
\newtheorem{cor}{Corollary}[section]
\newtheorem{lem}{Lemma}[section]
\newtheorem{prop}{Proposition}[section]
\theoremstyle{definition}
\newtheorem{defn}{Definition}[section]
\newtheorem{rem}{Remark}[section]

\numberwithin{equation}{section}

\def\T{\top}

\def\bpi{\boldsymbol{\pi}}
\def\O{\mathcal{O}}
\def\D{\mathcal{D}}

\newcommand{\Bs}{\operatorname{Bs}}

\newcommand{\ang}[1]{\langle #1\rangle}

\allowdisplaybreaks[4]

\begin{document}

\title{\bf Biot-Savart Theory and Global Helical Euler Flows in Exterior Cylinders}

\author{ {\Large Qian Ding$^{a, *}$,~~Jun Li$^{a,}$\footnote{Qian Ding (\texttt{zhuangzhuang8902@126.com}) and Jun Li (\texttt{lijun@nju.edu.cn}) are supported by National key research and development program of China (No. 2024YFA1013301) and National Natural Science Foundation of China (No. 12571236).},~~Dongjuan Niu$^{b,}$\footnote{Corresponding author. Dongjuan Niu (\texttt{djniu@cnu.edu.cn})  was partially supported by  Tianyuan Fund for Mathematics of the National Natural Science Foundation of China (No. 12526429) and the Natural Science Foundation of Beijing Municipality, China (No. 1252004).}} \vskip 0.4cm

$^a$~School of Mathematics, Nanjing University, Nanjing 210093, P.R.China\\
$^b$~School of Mathematical Sciences, Capital Normal University, Beijing 100048, P.R.China}
\date{}

\maketitle

\begin{abstract}  We study helically symmetric solutions of the three-dimensional incompressible Euler equations in exterior cylinder $\D=\O_{\ell}\times\mathbb{T}$ under the zero-swirl constraint. Because the exterior domain is unbounded and not simply connected, the vorticity and impermeability conditions do not uniquely determine the velocity, i.e., a one-dimensional helical harmonic mode remains under some specific far-fields condition. Therefore, by identifying the mode, the first ingredient is to construct the two versions of normalized exterior Biot-Savart operator $\Bs[\cdot]$ with the corresponding estimates between the gradient of the velocity and the vorticity. 
Next, based on the previous Biot-Savart theory, we obtain the existence of the global helical zero-swirl weak solutions  for helical axial vorticity $\omega_{0,3}\in L^p\cap L^1(\D)~(1<p\leq \infty)$, which satisfies the weighted estimates adapted to the exterior geometry. Moreover, under the assumption that the weighted vorticity condition $\ang r\omega_{0,3}\in L^{\infty}\cap L^1(\D)$, the uniqueness of Yudovich type holds in the Hodge-admissible velocity class.



\vskip 0.2 true cm

 \vskip 0.2 true cm

\end{abstract}

\tableofcontents

\section{Introduction}



The homogeneous, incompressible Euler equations are
\begin{equation}\label{a-1-001}\begin{cases}
\partial_t u+(u\cdot\nabla) u+\nabla P=0,\\
\nabla\cdot u=0,\\
u(0,x)=u_0(x)
\end{cases}
\end{equation}
in $\D\subset\mathbb{R}^3$,
where the unknowns $u=(u_1, u_2,u_3)(t, x)$ and $P=P(t, x)$ stand for the velocity field and the pressure of the fluid, respectively. If $\D$ is a domain with boundary, we impose the appropriate boundary conditions for equations \eqref{a-1-001}. 

Let $\omega=\nabla\times u$ denotes the vorticity of the velocity, which describes the axis and the strength of the infinitesimal rotation of the fluid. Consequently, at least in the sense of smooth solutions, equations \eqref{a-1-001} are equivalent to the vorticity equation
\begin{equation}\label{a-1-equiv}
\partial_t \omega+(u\cdot \nabla) \omega=(\omega\cdot \nabla)u,
\end{equation}
where the velocity field $u$ is recovered from the vorticity $\omega$ through the div-curl system 
\begin{equation}\label{a-1-005s}\begin{cases}
    \nabla\times u=\omega,\\
    \nabla\cdot u=0
\end{cases}
\end{equation}
in $\D$. In particular, when $\D$ has a boundary, we supplement this system with the slip boundary condition 
\begin{equation}\label{BC}
u\cdot \boldsymbol{n}=0,    
\end{equation}
where $\boldsymbol{n}$ is the  outward unit normal to the boundary $\partial\D$. If $\D$ is unbounded, we also need the suitable far-field condition. 

The relation between $u$ and $\omega$ is  so-called the Biot-Savart law (\cite{BV}, \cite{AA}). For example, when $\D=\mathbb{R}^3$ subject to the far-fields condition $u=o(1)$ as $|x|\rightarrow{\infty}$,

\begin{equation}\label{BS}
    u(x)=\int_{\mathbb{R}^3} K_3(x-y)\times \omega(y)dy,
\end{equation}
where
\begin{equation}\label{kernel}
    K_3(y)=\displaystyle\frac{y}{4\pi |y|^3}.
\end{equation}

 Remarkably, system \eqref{a-1-equiv}-\eqref{a-1-005s} reveals an interesting coupled hyperbolic-elliptic structure inherent to the incompressible Euler equations. In particular, the hyperbolic mode corresponds to the transport equation \eqref{a-1-equiv} for the vorticity $\omega$, whereas the elliptic mode arises from the Biot-Savart law \eqref{a-1-005s}.
 
 Local well-posedness of classical solutions to the incompressible Euler equations \eqref{a-1-001} is known for divergence-free initial data $u_0(x)\in H^m(\mathbb{R}^d)$ with $m>[\frac{d}{2}]+1\ (d\geq 2)$. See Theorem 3.4 of Majda-Bertozzi \cite{AA} for example. A comprehensive survey of the development of local well-posedness can be found in \cite{BB, EM-002, GN-001, KT-001, KP-001, LL-001} and the references therein. In two dimensions, global well-posedness of smooth solutions was established by McGrath \cite{MFJ-001}, Wolibner \cite{WW-001}, Kikuchi \cite{KK-001} for the whole space $\mathbb{R}^2$, bounded domains, and exterior domains, respectively. For weak solutions of the two dimensional incompressible Euler equations \eqref{a-1-001}, Yudovich \cite{VY} proved global existence and uniqueness when the initial vorticity  satisfies $\omega_0\in L^{\infty}\cap L^1(\mathbb{R}^2)$. This result was extended by Yudovich \cite{VY-1} to bounded domains under a restriction on the growth of the $L^p$-norm of vorticity as $p\to+\infty$, and by Vishik \cite{V} to certain Besov-type spaces. If the initial vorticity $\omega_0\in L^p\cap L^1$ with $p>1$, DiPerna-Majda \cite{DM} established global existence. For initial vorticities with additional structure, such as vortex patches and vortex sheets, we refer to Delort \cite{DJM-001}, Chemin \cite{JYC}, Bertozzi-Constantin \cite{BC-001}, Majda \cite{AM-001}, Evans-M\"uler \cite{EM-001} and Liu-Xin \cite{LX-001}. In contrast with these two-dimensional global results, global well-posedness in three dimensions remains a longstanding open problem, primarily due to the nonlinear vortex-stretching $(\omega\cdot\nabla)u$ appearing in \eqref{a-1-equiv}. 
 In two dimensions, vorticity is a scalar quantity and obeys a homogeneous transport equation with no stretching. Global dynamical stability of uniformly rotating solutions of the three-dimensional incompressible Euler equation \eqref{a-1-001} was recently established by Guo-Pausader-Widmayer \cite{GPW-002} and Guo-Huang-Pausader-Widmayer \cite{GPW-001}. Without rotation, finite-time blowup has been established for certain axisymmetric $C^{1, \alpha}$ and $H^m$ solutions with $m>\frac{5}{2}$. See Elgindi \cite{TE}, Chen-Hou \cite{CH-001}, C$\rm\acute{o}$rdoba Martinez-Zheng \cite{DLF} and Chae \cite{CD}.


The incompressible Euler equations \eqref{a-1-001} possess several symmetric classes in which global well-posedness of three-dimensional symmetric solutions can be investigated. The most familiar example is axisymmetry. Under axiymmetry and the zero-swirl assumption, global well-posedness was established by Majda \cite{AM}, Saint-Raymond \cite{SR}, Chae-Kim \cite{CK-001}, Jiu-Liu-Niu \cite{JLN-01},  Jiu-Xin \cite{JX-001} for classical or weak solutions in the corresponding setting. On periodic domains, using the convex integration method pioneered by De Lellis-Sz$\rm\acute{e}$kelyhidi Jr. \cite{DSJ-001, DSJ-002}, Sz$\rm\acute{e}$kelyhidi Jr. \cite{LS} and Wiedemann \cite{EW-001} constructed global admissible $L^2$ weak solutions.




Another important symmetry of the three-dimensional incompressible Euler equations is helical symmetry. A three-dimensional helical flow  can be realized in any general cylindrical domain, keeping invariant under a simultaneous rotation around and a translation along the cylindrical axis. Mathematically,  every cylindrical domain can be expressed as $\Sigma\times\mathbb{R}$ with $\Sigma$ being a union of radially symmetric connected domains in $\mathbb{R}^2$. To formulate helical flows precisely, for constant $\kappa>0$ and $\theta\in\mathbb{R}$, we define a two-parameter helical mapping
\begin{equation}\label{a-2-001}
S_{\theta}^{\kappa}: \Sigma\times\mathbb{R}\to \Sigma\times\mathbb{R},~~
S_\theta^{\kappa}(x)=
\begin{pmatrix}
	x_1 \cos\theta+x_2 \sin\theta\\
	x_2 \cos\theta-x_1 \sin\theta\\
	x_3+\kappa\theta
\end{pmatrix}.
\end{equation}
Without loss of generality, we set $\kappa=1$ throughout the paper and write $S_{\theta}:=S_{\theta}^{1}$. With the notation \eqref{a-2-001}, helical scalar functions and helical vector fields are defined as follows:

\begin{defn}\label{lem-a2-1} (Helical scalar function and helical vector field) {\it  Under the notation \eqref{a-2-001}, 
\begin{itemize}
\item A scalar function $f: \Sigma\times\mathbb{R}\to \mathbb{R}$ is helical if $f(S_\theta(x))=f(x)$ for every $\theta\in\mathbb{R}$;

\item A vector field $\boldsymbol{v}:\Sigma\times\mathbb{R}\to\mathbb{R}^3$ is helical if $\boldsymbol{v}(S_{\theta}(x))=S_{\theta}^{0}(\boldsymbol{v}(x))$ for every $\theta\in\mathbb{R}$.
\end{itemize}}
\end{defn}

According to \eqref{a-2-001} and Definition \ref{lem-a2-1}, helical scalar functions and vector fields are always periodic in the third variable $x_3$ with  period $2\pi$ when $\kappa=1$. Therefore, it is reasonable to use the linear topological space $\Sigma\times\mathbb{T}$ instead of $\Sigma\times\mathbb{R}$ with $\mathbb{T}=\mathbb{R}/2\pi$.

For a helical smooth solution $(u, P)$ of  the three-dimensional incompressible Euler equations \eqref{a-1-001}, the vorticity $\omega$ can be written accordingly as $$\omega=\omega_3\boldsymbol{\xi}+(\partial_2\boldsymbol{\eta}, -\partial_1\boldsymbol{\eta}, 0)^{\top}, $$ and
\begin{equation}\label{a-1-006}
\partial_t\omega_3+(u\cdot \nabla)\omega_3=\partial_2\boldsymbol{\eta}\partial_1 u_3-\partial_1\boldsymbol{\eta}\partial_2 u_3,
\end{equation}
where the corresponding helical swirl, $\boldsymbol{\eta}:=u\cdot\boldsymbol{\xi}$ with $\boldsymbol{\xi}=(x_2, -x_1, 1)^{\top}$, satisfies
\begin{equation}\label{a-2-004}
    \partial_t\boldsymbol{\eta}+u\cdot\nabla\boldsymbol{\eta}=0.
\end{equation}
Transport equation \eqref{a-2-004} shows that the helical swirl $\boldsymbol{\eta}$ remains zero if it vanishes initially. Under helical symmetry and the zero-swirl assumption, the vorticity has the special form 
\begin{equation}\label{a-2-005}
\omega=\omega_3\boldsymbol{\xi},
\end{equation}
with $\omega_3$ fulfilling the homogeneous transport equation \eqref{a-1-006} with $\boldsymbol{\eta}=0$, which is 
\begin{equation}\label{a-2-006}
\partial_t \omega_3+(u\cdot \nabla) \omega_3=0.
\end{equation}
This makes it possible to control the H\"older-like or $L^p$-like norms of the vorticity. Consequently, global well-posedness of zero-swirl helical weak solutions is thereby reduced to the study of the Biot-Savart law determined by problem \eqref{a-1-005s} with \eqref{BC}, together with the BKM-type continuation argument in the relevant settings.

The global well-posedness to the three-dimensional Euler equations under helical symmetry has been extensively investigated. When $\Sigma$ is bounded and simply connected, the global well-posedness was obtained by Dutrifoy \cite{AD} for classical solutions and by Ettinger-Titi \cite{ES} for weak solutions. In the latter work, the authors exploit the two-dimensional nature of helical symmetry (Lemma \ref{lem-a2-3} of \cite{ES}) to reduce problem \eqref{a-1-005s} with boundary condition \eqref{BC} into a two-dimensional uniform elliptic equation with variable coefficients for a stream function. This reduction uses incompressibility and the simple connectivity of $\Sigma$. Consequently, the Biot-Savart law can be established through the standard $L^p$-theory of second-order elliptic equations in bounded domains. This result can be extended to the general bounded $\Sigma$ using the elliptic estimates in Lemma 2.2 of Saranen \cite{JS}.
 
 When $\Sigma=\mathbb{R}^2$, Bronzi-Lopes-Lopes \cite{BLN} solved problem \eqref{a-1-005s}  subject to the far-field condition $u=o(1)$ as $|x'|\to\infty$ using explicit representation
 \begin{equation}\label{BSF1}
 u=\nabla\times (G*\omega),
 \end{equation}
where the operator $G=\frac{1}{8\pi^3}(G_{2D}+G_{3D})$ and 
\begin{equation}\label{kernelfun}
G_{2D}(x)=-\ln|x'|,~~G_{3D}(x)=\sum\limits_{n=1}^{+\infty}K_0(n|x'|)\cos(n x_3).
\end{equation}
Here {\scriptsize $\displaystyle K_0(z)=\int_0^{+\infty}\frac{\cos(z\tau)}{\sqrt{1+\tau^2}}d\tau (z\geq 0)$} is the modified Bessel function of the second kind (see Lemma \ref{lem-a2-10} for further properties). This implies both two-dimensional ($G_{2D}$) and three-dimensional ($G_{3D}$)  behaviors for the helical symmetric solutions. Based on the delicate decay estimates  of the kernels $G_{2D}$ and $G_{3D}$ as $|x'|\to\infty$, the authors in \cite{BLN} built the global well-posedness when the initial vorticity $\omega_{0, 3}\in L_{com}^{p} (p>\frac{4}{3})$ with compact support.  Jiu-Li-Niu \cite{JLN} subsequently improved this result when $\omega_{0, 3}\in L^p\cap L^1$ with $1<p<\infty$ without the assumption of compact support subject to the far-field condition $u=o(|x'|)$ as $|x'|\to\infty$ essentially utilizing the Biot-Savart formula between $u$ and $\omega_3$, i. e.,
\begin{equation}\label{BSF2}
u=(\nabla_x G*\omega_3)\times \boldsymbol{\xi}+(\nabla_x G \times \boldsymbol{\xi})*\omega_3 +(0, 0, -\frac{1}{2\pi}\int_{\mathbb{R}^2 \times\mathbb{T}}\omega_3(y)dy).
 \end{equation}
 Later, Guo-Zhao \cite{GZ} also obtained the global well-posedness when the initial vorticity $\omega_0:=\omega_{0, 3}(x)\boldsymbol{\xi}\in L^{\infty}\cap L^1$.  It should be highlighted that the aforementioned results concern the case of zero-swirl.
To our knowledge, global well-posedness in the presence of non-zero swirl remains open.

Motivated by these two bodies of work, it is a natural subject whether global weak solutions of the incompressible Euler equations \eqref{a-1-001}  with helical symmetry can be constructed in some unbounded, non-simply connected domains $\D$. Specifically, we intend to study the following initial-boundary value problem in the exterior cylinder
\begin{equation}\label{eu}\begin{cases}
\partial_t u+(u\cdot\nabla) u+\nabla P=0,~~\nabla\cdot u=0,\\
u(0,x)=u_0(x), \\
u\cdot\boldsymbol{n}\bigl|_{\partial\D}=0
\end{cases}
\end{equation}
in $\D:=\O_{\ell}\times\mathbb{T}$, where the exterior domain $\O_{\ell}=\mathbb{R}^2\backslash B_{\ell}(0)$ and $B_{\ell}(0)$ is the two-dimensional disk centered at the origin and with radius $\ell$. In addition,   $\boldsymbol{n}:=-(x_1, x_2, 0)^{\top}/\ell$ is the outward unit normal vector on $\partial\D$.

The aim of this paper is to give a positive answer to this subject for one representative case $\Sigma=\O_{\ell}$ for any positive $\ell$. We intend to show that under the assumptions of helical symmetry and the vanishing helical swirl, when $\omega_{0, 3}(x)\in L^p\cap L^1(\D)$ for $1<p<+\infty$, there exists a global weak solution of problem \eqref{eu}. In particular, when $p=+\infty$, it is also natural to investigate the uniqueness of this kind of weak solutions by tracking the argument in Yudovich \cite{VY}.

It should be emphasized that, even in the zero-swirl class, the global well-posedness of solutions to 3D Euler equations with helical symmetry in the exterior cylinder is not a routine generalization of the whole-space and bounded cases. Generally speaking, the exterior cylinder is an unbounded, non-simply connected domain, which leads to topological obstructions. Specifically, to establish the global well-posedness of \eqref{eu}, one core difficulty lies in the Biot-Savart law, which provides an explicit vorticity-velocity formula and the associated estimates between $u$ and the $\omega$. By means of the classical Calder\'{o}n–Zygmund theory (e.g. \cite{VY-1}), we recall from \eqref{BS} in the full spaces $\mathbb{R}^3$ that 
\begin{equation*}
\|\nabla u\|_{L^{p}(\mathbb{R}^3)}\leq \frac{Cp^2}{p-1}\|\omega\|_{L^{p}(\mathbb{R}^3)},~~1<p<+\infty.
\end{equation*}
For the general bounded domain $\Omega \subset \mathbb{R}^3$ with the smooth boundary $\partial\Omega$ (if applicable),  a slight modification of Lemma 5 in Bourguignon-Brezis \cite{BB} yields
\begin{equation}\label{a-1-007}
\|u\|_{W^{1, p}(\Omega)}\leq C(\Omega, p)(\|\omega\|_{L^p(\Omega)}+\|u\|_{L^p(\Omega)}),~~1<p<+\infty.
\end{equation}
As for the helical version of the Biot-Savart law in $\mathbb{R}^2\times \mathbb{T}$, it can be recovered via \eqref{BSF2} and the corresponding estimates are shown in Lemma 3.3 of \cite{JLN}, i. e.,
\begin{equation}
    \|u\|_{W^{1,p}_{loc}(\mathbb{R}^2\times \mathbb{T})}\leq C(p)\|\omega\|_{L^p\cap L^1(\mathbb{R}^2\times \mathbb{T})}, ~~1<p<+\infty.
\end{equation}

However, the aforementioned Biot–Savart formula breaks down, as \(\D\) is non-simply connected and unbounded domain. Consequently, the derivation of the desired helical Biot–Savart law on this exterior domain is far more involved. More precisely, the main difficulties to solve the problem \eqref{a-1-005s}-\eqref{BC} in $\D$, arise from three aspects. First,  consistent with the results in \cite{JLN}, it is necessary to impose appropriate far-field condition to match them with the equations as well as the corresponding  corresponding impermeability boundary condition. We emphasize that the far-fields condition \(u=o(|x'|)\) as \(|x'|\to\infty\) is a natural condition for the solvability of problem \eqref{a-1-005s} with \eqref{BC} (see Remark \ref{lem-a3-211} for further details), which is weaker than the standard decay condition \(u=o(1)\) at infinity. Second, the non-simply connected feature of $\D$ always induces the non-uniqueness of problem  \eqref{a-1-005s}-\eqref{BC} which is different from the bounded case and the full space case. To be more specific, the helical zero-swirl harmonic field
\begin{equation}\label{harmonic}
    H(x):=\left(\frac{x_2}{r^2}, -\frac{x_1}{r^2}, -1\right)^{\top}
\end{equation}
spans the remaining harmonic kernel under the reasonable far-fields condition above (see Remark \ref{lem-a3-211}), and therefore the natural Biot-Savart law in the exterior cylinder $\D$ is
\begin{equation}\label{BSfor}
u=\Bs[\omega_3]+\gamma H(x) ~(\gamma\in\mathbb{R}).
\end{equation}
Thus one must identify the topological obstruction and impose a normalization, or equivalently prescribe the circulation/harmonic datum. Third, different from the previous results, the uniform estimates between $\nabla u$ and $\omega_3$ is difficult because of the complicated reformulation and the strong singularity at infinity.

Our key strategy for solving the problem \eqref{a-1-005s} with \eqref{BC} under the far-fields condition $u=o(|x'|)$ as $|x'|\to\infty$  relies on Fourier analysis and the theory of second-order elliptic equations. Our approach consists of two main steps, as outlined below. On the one hand, we introduce two auxiliary second-order elliptic problems \eqref{a-3-004} and \eqref{a-3-040}, equipped with homogeneous Dirichlet boundary conditions on \(\partial\D\). We solve them via Fourier expansion and derive relevant estimates using elliptic equation theory. Furthermore, in Remark \ref{lem-a3-21}, we identify a complete basis for the homogeneous problem associated with \eqref{a-3-004}. On the other hand, we turn to problem \eqref{a-4-003}, which is an equivalent reformulation of \eqref{a-1-005s}–\eqref{BC}. We further rewrite \eqref{a-4-003} as a second-order elliptic problem \eqref{a-4-004} with the incompressibility constraint imposed on \(\partial\D\). It should be noted that problem \eqref{a-4-003} seemed overdetermined due to the two kinds of boundary conditions. In fact, by virtue of the properties of helical flows, we can readily establish the unique solvability of this system combining with the results for the auxiliary problems obtained in the first step. Notably, this solution $u$ of problem \eqref{a-4-003} also satisfies the vanishing helical swirl condition. Based on the above arguments, Theorem \ref{lem-a4-3} establishes the following weighted Biot-Savart-type estimate on \(\D\):
\begin{equation*}
\|r^{-1}u\|_{L^{p^*}(\D)}+\|r^{-\alpha}u\|_{W^{1, p}(\D)}\leq C(\ell, p)\|\omega_3\|_{L^p\cap L^1(\D)},
\end{equation*} 
with \(1\leq\alpha<2\) and \(p\alpha>2\). This estimate is a modified version of \eqref{a-1-007}, suitable for the unbounded, non-simply connected domain \(\D\). In the proof of global well-posedness, the well-posedness of approximate solutions, the BKM criterion, the Leray projection and uniform estimates over \(\D\) all depend crucially on the above Biot-Savart law.

The rest of the paper is organized as follows. Section \ref{a-ii} collects preliminary materials, including notation, Fourier expansion results, properties of helical symmetry, and the main theorems of this work. Section \ref{a-iv} and Section \ref{a-v1} focus on the auxiliary second-order elliptic problems with homogeneous Dirichlet and Neumann boundary conditions for the analysis of the Bior-Savart law and the pressure as well as the Leray projection, respectively. In Section \ref{a-v}, we establish the Biot-Savart law and the corresponding uniform estimates. Section \ref{a-vi} and Section \ref{a-vii} complete the proofs of the main results: namely, the global existence of helical weak solutions to the incompressible Euler system \eqref{a-1-001} with boundary conditions \eqref{BC} over the domain \(\D\) when $\omega_{0,3}\in L^p\cap L^1\ (p<\infty)$ and the weighted uniqueness of Yudovich type with $p=\infty$ and $\langle r\rangle \omega_{0,3}\in L^{\infty}\cap L^1$, respectively. Modified Bessel functions are stated in Appendix \ref{a-B} and  the detailed calculations are presented in Appendix \ref{a-A}.

\section{Preliminary and main results}\label{a-ii}

In this section, we first collect the Fourier notation and basic helical properties. At the end, we will introduce our main results including the exterior Biot-Savart law of helical version and global well-posedness. For clarify, hereafter we always denote $\D=\O_{\ell}\times\mathbb{T}$ for any fixed positive $\ell$.


\subsection{Fourier notation}\label{a-ii-1}

Denote the usual cylindrical coordinate $(r, \theta, x_3)$ such that $(x', x_3)=(r\cos\theta, r\sin\theta, x_3)\in \D$. As is well known, for a smooth function $g(x',x_3)\in C^{\infty}(\D)$, the cylindrical spectrum expansion in $(\theta, x_3)$ is (cf. \cite{CH} for instance)
\begin{equation}\label{a-3-li-001}
    g(x)=\bpi_1(g)(r)+\bpi_2(g)(x')+\bpi_3(g)(x),
\end{equation}
with
\begin{equation}\label{a-3-li-002}\begin{cases}
    \bpi_1(g)(r)=\displaystyle\frac{1}{2\pi}\int_0^{2\pi}\bpi_0(g)(x')d\theta,\\[3mm]
    \bpi_2(g)(x')=\sum\limits_{k=1}^{+\infty}(\bpi_2^{k1}(g)(r)\cos(k\theta)+\bpi_2^{k2}(g)(r)\sin(k\theta)),\\[3mm]
    \bpi_3(g)(x)=\sum\limits_{n=1}^{+\infty}(\bpi_3^{n1}(g)(x')\cos(nx_3)+\bpi_3^{n2}(g)(x')\sin(n x_3)),
\end{cases}
\end{equation}
where
\begin{equation}\label{a-3-li-003}\begin{cases}
\bpi_0(g)(x')=\displaystyle\frac{1}{2\pi}\int_{-\pi}^{\pi}g(x', x_3)dx_3,\\[2mm]
(\bpi_3^{n1}(g), \bpi_3^{n2}(g))(x')=\displaystyle\frac{1}{\pi}\int_{-\pi}^{\pi}g(x', x_3)(\cos(n x_3), \sin(n x_3))dx_3,\\[2mm]
(\bpi_2^{k1}(g), \bpi_2^{k2}(g))(r)=\displaystyle\frac{1}{\pi}\int_0^{2\pi}\bpi_0(g)(x')(\cos(k \theta), \sin(k\theta))d\theta.
\end{cases}
\end{equation}

The projections in \eqref{a-3-li-002}-\eqref{a-3-li-003} commute with radial multiplication and differentiation and diagonalize the Laplacian as follows:
\begin{equation}\label{a-3-li-004}\begin{cases}
    [\bpi_{*}^{\dagger}, r]=0,~~[\bpi_{*}^{\dagger}, \partial_r]=0,~~[\bpi_3, x_j]=0~(j=1, 2),\\[2mm]
    -\Delta\bigl|_{\bpi_1}=-\partial_r^2-\frac{1}{r}\partial_r,\\[2mm]
    -\Delta\bigl|_{\bpi_2^{ki}}=-\partial_r^2-\frac{1}{r}\partial_r+\frac{k^2}{r^2}\cdot,~~k\geq 1,~~ i=1, 2, \\[2mm]
    -\Delta\bigl|_{\bpi_3^{nj}}=-\Delta_{x'}+n^2\cdot,~~n\geq 1,~~ j=1, 2,\\[2mm]
    -\Delta\bigl|_{\bpi_2^{ki}\circ\bpi_3^{nj}}=-\partial_r^2-\frac{1}{r}\partial_r+\frac{k^2}{r^2}\cdot+n^2\cdot,~~n, k\geq 1,~~ i, j=1, 2.
\end{cases}
\end{equation}
Here $\Delta_{x'}=\partial_1^2+\partial_2^2$, $[A, B]=AB-BA$ and $-\Delta\bigl|_{\bpi_{*}^{\dagger}}(g):=-\Delta(\bpi_{*}^{\dagger} (g))$ for any $\bpi_{*}^{\dagger}$ and smooth function $g$.

In line with the theory of ordinary differential equations, two linearly independent eigen-functions $I_{\nu}(z)$ and $K_{\nu}(z)$  corresponding to the zero eigenvalue of the differential operator $-\Delta\bigl|_{\bpi_2^{ki}\circ \bpi_3^{nj}}$ are called the modified Bessel functions, which satisfy the following ordinary differential equation under the change of variables $z=nr$ and $\nu=k$:
\begin{equation}\label{a-2-101}
y''(z)+z^{-1}y'(z)-(1+\nu^2 z^{-2})y(z)=0,
\end{equation}
where $\nu$ is the order of the modified Bessel functions. The modified  Bessel indentites and uniform asymptotics used below are collected in Appendix \ref{a-B}.


\subsection{Properties of helical symmetry}
Differentiating the helical action gives the following equivalent infinitesimal characterization, which is first established in \cite{ES}:
\begin{lem}\label{lem-a2-2}  {\it Under Definition \ref{lem-a2-1}, with $\boldsymbol{\xi}=(x_2, -x_1, 1)^{\top}$,

\begin{itemize}
\item a continuously differential function $f:\Sigma\times\mathbb{T}\to \mathbb{R}$ is helical if and only if 
\begin{equation}\label{a-2-002}
\boldsymbol{\xi}\cdot\nabla f=0.
\end{equation}

\item a continuously differential vector filed $\boldsymbol{v}=(v_1, v_2, v_3)^{\top}:\Sigma\times\mathbb{T}\to \mathbb{R}^3$ is helical if and only if 
\begin{equation}\label{a-2-003}
    \boldsymbol{\xi}\cdot\nabla \boldsymbol{v}=(v_2, -v_1, 0)^{\T}.
\end{equation}
\end{itemize}}
\end{lem}


 In fact, three-dimensional helically symmetric functions or vectors have the following two-dimensional representation, which is first introduced in Proposition 2.1 of \cite{LMNNT} in the bounded domain $B_1(0)\times \mathbb{T}$. Now, we state a similar conclusion in the exterior domain. 
 
 \begin{lem}\label{lem-a2-3} {\it For $x\in\D$, set $y(x)=(x_1\cos x_3-x_2\sin x_3, x_1\sin x_3+x_2\cos x_3)^{\top}\in\O_{\ell}$. Under Definition \ref{lem-a2-1}, one has

 \begin{itemize}
\item if any function $f(x): \D\to\mathbb{R}$ is helical, then there exists a unique $q=q(y_1,y_2):\O_{\ell}\to\mathbb{R}$ such that $f(x)=q(y(x))$.

\item if any vector field  $\boldsymbol{v}(x)=(v_1, v_2, v_3)(x):\D\to\mathbb{R}^3$ is helical, then there exists a unique $\boldsymbol{w}=(w_1, w_2, w_3)(y_1,y_2):\O_{\ell}\to\mathbb{R}^3$ such that $\boldsymbol{v}(x)=S_{x_3}^{0}(\boldsymbol{w}(y(x))$.
\end{itemize}}
\end{lem}
For simplicity, we omit the proof here. This two-dimensional representation ensures the following Sobolev embedding theorem:
\begin{lem}\label{lem-a3-100} {\it For $u\in W^{1, r}(\D)$ being a helical function or vector field, one has
\begin{equation}\label{a-3-114}
\|u\|_{L^{\frac{2r}{2-r}}(\D)}\leq C(r)\|u\|_{W^{1, r}(\D)}~(1<r<2),
\end{equation}
and
\begin{equation}\label{a-3-1141}
\|u\|_{L^{\infty}(\D)}\leq C(r)\|u\|_{W^{1, r}(\D)}~(2<r<+\infty).
\end{equation}
}    
\end{lem}

\begin{proof} We just show the case of the helical function, and the case of the helical vector field can be proved in the same way.

Lemma \ref{lem-a2-3} implies that there exists a function $q(y): \O_{\ell}\to \mathbb{R}$, such that $u(x)=q(y(x))$ for $y(x)$ defined in Lemma \ref{lem-a2-3}.

A direct verification yields that
\begin{equation*}
    \int_{\mathbb{T}}dx_3\int_{\O_{\ell}}|u(x)|^r dx'=\int_{\mathbb{T}}dx_3\int_{\O_{\ell}}|q(y(x))|^r dx'=2\pi\int_{\O_{\ell}}|q(y)|^r dy,
\end{equation*}
and
\begin{equation*}
    \int_{\mathbb{T}}dx_3\int_{\O_{\ell}}|\nabla u(x)|^r dx'\geq \int_{\mathbb{T}}dx_3\int_{\O_{\ell}}|\nabla q(y(x))|^r dx'=2\pi\int_{\O_{\ell}}|\nabla q(y)|^r dy.
\end{equation*}

Combining these two formulas with the two-dimensional Sobolev embedding theorem arrives at 
\begin{equation*}
    \|u\|_{L^\frac{2r}{2-r}(\D)}=(2\pi)^{\frac{2-r}{r}}\|q\|_{L^{\frac{2r}{2-r}}(\O_{\ell})}\leq C(2\pi)^{\frac{2-r}{r}}\|q\|_{W^{1, r}(\O_{\ell})}\leq C\|u\|_{W^{1, r}(\D)}.
\end{equation*}
Therefore, we obtain \eqref{a-3-114}. The proof of \eqref{a-3-1141} can be obtained in the same way with Sobolev embedding theorem  in 2D. Finally, we finish the proof of Lemma \ref{lem-a3-100}.
\end{proof}

In addition, under helical symmetry, the  Fourier projections obey the following mode-selection identities, which play an important role in establishing the unique solvability of the div-curl system \eqref{a-1-005s} with \eqref{BC}. Here, for $n, m\geq 1$, set $\bpi_{3, n0}^i:=\bpi_1\circ\bpi_{3}^{ni}, \bpi_{3, nm}^{ij}:=\bpi_2^{mj}\circ \bpi_{3}^{ni}$.

\begin{lem}\label{lem-a3-0}  {\it A continuously differential helical vector field $\boldsymbol{v}=(v_1, v_2, v_3)^{\top}: \D
\to \mathbb{R}^3$ satisfies
\begin{equation}\label{a-2-0030}
\bpi_2(v_i)=g_i^1(r)\cos\theta+g_i^2(r)\sin\theta (i=1, 2),~~\bpi_2(v_3)=0.
\end{equation}

In addition, one has
\begin{equation}\label{a-3-102}
\bpi_{3, nn}^{11}(v_3)+\bpi_{3, nn}^{22}(v_3)=0,~~\bpi_{3, nn}^{12}(g)-\bpi_{3, nn}^{21}(g)=0,~~n\geq 1,
\end{equation}
and
\begin{equation}\label{a-3-103}\begin{cases}
\bpi_{3, n0}^{1}(v_3)=\bpi_{3, n0}^{2}(v_3)=0;~~\bpi_{3, nm}^{ij}(v_3)=0,\ \ n, m\geq 1, n\neq m, i, j=1, 2,\\
\bpi_{2}^{kj}(v_3)=0,~~k\geq 1, j=1, 2.
\end{cases}
\end{equation}
}    
\end{lem}

\begin{proof} The expression \eqref{a-2-0030} comes from \eqref{a-2-003} and a direct verification with the notations of operators $\bpi_i$.

Next, we just show $\bpi_{3, nn}^{11}(v_3)+\bpi_{3, nn}^{22}(v_3)=0$ for $n\geq 1$ and the others in \eqref{a-3-102}-\eqref{a-3-103} can be verified in the same way.

By Lemma \ref{lem-a2-3}, there exists a unique locally integrable function $q=q(y_1, y_2):\O_{\ell}\to \mathbb{R}$ such that
\begin{equation*}
    v_3(x_1, x_2, x_3)=q(r\cos(x_3+\theta), r\sin(x_3+\theta)).
\end{equation*}
Thus,
\begin{equation*}\label{a-3-104}\begin{aligned}
    &\bpi_{3, nn}^{11}(v_3)+\bpi_{3, nn}^{22}(v_3)\\
    =&\int_0^{2\pi}d\theta \int_{-\pi}^{\pi}q(r\cos(x_3+\theta), r\sin(x_3+\theta))\cos(n(x_3-\theta))dx_3\\
    =&\int_{-\frac{\pi}{2n}}^{2\pi-\frac{\pi}{2n}}d\beta\int_{-\pi+\frac{\pi}{2n}}^{\pi+\frac{\pi}{2n}}q(r\cos(z_3+\beta), r\sin(z_3+\beta))\cos(n(z_3-\beta)-\pi)dz_3\\
    =&-\int_0^{2\pi}d\theta \int_{-\pi}^{\pi}q(r\cos(x_3+\theta), r\sin(x_3+\theta))\cos(n(x_3-\theta))dx_3\\
    =&-\bpi_{3, nn}^{11}(v_3)-\bpi_{3, nn}^{22}(v_3).
\end{aligned}
\end{equation*}
This yields $\bpi_{3, nn}^{11}(v_3)+\bpi_{3, nn}^{22}(v_3)=0$ for $n\geq 1$ and we complete the proof of Lemma \ref{lem-a3-0}.
\end{proof}

\subsection{Definition of weak solutions and main results}

The definition of weak solution to problem \eqref{eu}  can be stated as:
\begin{defn}\label{lem-a2-05}  {(Weak solution)} {\it
	For $u_0 \in L_{loc}^2(\D)$ and  $T>0$, a vector field $u(t,x)\in L^{\infty}([0,T);L_{loc}^2(\D))$ is called a weak solution of problem \eqref{eu} if
	\begin{itemize}
	
	\item for every $\Phi(t, x)\in C_0^{\infty}([0,T)\times \overline{\D}; \mathbb{R}^3)$ with $\nabla\cdot\Phi=0$ and $\Phi\cdot\boldsymbol{n}\bigl|_{\partial\D}=0$,
	\begin{equation}\label{a-2-007}
	\int_{0}^{T}\int_{\D}( u\cdot \Phi_t+u\otimes u:\nabla\Phi)~dxdt=-\int_{\D} u_0(x)\cdot \Phi(0,x)dx.
	\end{equation}

	\item for any function $\phi(t, x)\in C_0^\infty([0,T)\times\overline{\D})$,
	\begin{equation}\label{a-2-008}
	\int_{0}^{T}\int_{\D} u\cdot\nabla\phi ~dxdt=0.
	\end{equation}
	\end{itemize}}
\end{defn}

The study of global well-posedness of problem \eqref{a-1-001} with \eqref{BC} (or problem \eqref{eu}) lies in the helical Biot-Savart law. Due to the topology of the  exterior cylinder, we have to take the circulation into consideration and define the helical harmonic field
\begin{equation}\label{a-2-0100}
H(x)=(\frac{x_2}{r^2}, -\frac{x_1}{r^2}, -1).
\end{equation}

Before presenting the results of the global well-posedness of weak solutions to \eqref{eu}, we first introduce two versions of the exterior helical Biot-Savart law. The first reads the following.

\begin{thm}\label{lem-a4-3} {(Exterior helical Biot-Savart law-Version I)}   
{\it Let $\omega=\omega_3\boldsymbol{\xi}$ with any helical function $\omega_3\in L^p\cap L^1(\D)$ for any $1<p<+\infty$, problem \eqref{a-1-005s} with \eqref{BC} subject to the far-fields condition $u=o(|x'|)$ as $|x'|\to\infty$ has helical zero-swirl solutions with unique form
\begin{equation}\label{a-2-011}
u=\Bs[\omega_3]+\gamma H(x)~(\gamma\in\mathbb{R}),
\end{equation}
where the unique normalized solution $\Bs[\omega_3]$ is characterized by $\lim\limits_{|x'|\to\infty}\bpi_0(\Bs[\omega_3])=0$, satisfying
\begin{equation}\label{a-4-033b}
\|r^{-1}u\|_{L^{p^*}(\D)}+\|r^{-1}\nabla u\|_{L^p(\D)}+\|r^{-\alpha}u\|_{W^{1, p}(\D)}\leq C(\ell, p)(\|\omega_{3}\|_{L^p\cap L^1(\D)}+|\gamma|).
\end{equation} 
More precisely, with the operator $\boldsymbol{L}$ defined in Theorem \ref{lem-a3-1},
\begin{equation}\label{a-4-033c}\begin{cases}
   \bpi_0(u)=(\frac{1}{4\pi^2}\iiint_{\O_r\times\mathbb{T}}\omega_3 dx+\gamma)H(x),\\[2mm]
   \|\bpi_3(u)-(x_1, x_2, 0)\partial_3\boldsymbol{L}[\bpi_3(\omega_3)]\|_{W^{1, p}(\D)}\leq C(\ell, p)\|\omega_3\|_{L^p\cap L^1(\D)}.
\end{cases}
\end{equation}
Here, $1\leq \alpha<2$ and $p\alpha>2$, $p^*=\frac{2p}{2-p}$ when $1<p<2$ and $2<p^*<+\infty$ when $p\geq 2$.
}
\end{thm}

Furthermore, for the vorticity $\omega=\omega_3\boldsymbol{\xi}\in L^p\cap L^1(\D)$ with $p>1$, there holds a stronger version of the exterior helical Biot-Savart law, which states 
\begin{thm}\label{lem-a2-li-09} {(Exterior helical Biot-savart law-Version II)}  {\it Under the assumption and notations in Theorem \ref{lem-a4-3}, when $\omega=\omega_3\boldsymbol{\xi}\in L^p\cap L^1(\D)$, $u=\Bs[\omega_3]+\gamma H(x)~(\gamma\in\mathbb{R})$ satisfies
\begin{equation}\label{a-2-009}
\|u+\gamma (0, 0, 1)\|_{L^{p^*}(\D)}+\|\nabla u\|_{L^{p}(\D)}\leq C(\ell, p)(\|\omega\|_{L^p\cap L^1(\D)}+|\gamma|).
\end{equation}
Moreover, for every $p\ge4$,
\begin{equation}\label{a-2-010}
\|\nabla u\|_{L^p(\D)}\le C(\ell) p(\|\omega\|_{L^p\cap L^1(\D)}+|\gamma|).
\end{equation}}
\end{thm}

With the help of the preceding preparations, we are now ready to present the global existence for  problem \eqref{eu} under the helical symmetric assumption and $\omega_{0, 3}\in L^p\cap L^1(\D)$ with $1<p<+\infty$:

\begin{thm}\label{lem-a2-06} {(Global existence for finite $p$)} {\it
For any helical function $\omega_{0, 3}\in L^p\cap L^1(\D)$ with $1<p<+\infty$, let 
\begin{equation}\label{con}
  u_0=\Bs[\omega_{0, 3}]+\gamma_0 H(x)  
\end{equation}
 be the initial velocity with any given constant $\gamma_0$. Then for any $T>0$, there exists a helical zero-swirl weak solution pair $(u, P)$ with $u=\Bs[\omega_3]+\gamma_0 H(x)$  
to problem \eqref{eu} as defined in Definition \ref{lem-a2-05}.
Moreover, the following estimates stand
\begin{equation}\label{d-011}\begin{aligned}
&\|r^{-1}u\|_{L^{\infty}([0, T]; L^{p^*}(\D))}+\|r^{-\alpha}u\|_{L^{\infty}([0, T]; W^{1, p}(\D))}+\|\omega_3\|_{L^{\infty}([0, T]; L^p\cap L^1(\D))}\\
\leq& C(T, \ell, p)(\|\omega_{0, 3}\|_{L^p\cap L^1(\D)}+|\gamma_0|),
\end{aligned}
\end{equation}
and
\begin{equation}\label{d-021}
    \|r^{-2}P\|_{L^{\infty}([0, T]; L^{\frac{p'}{2-p'}}(\D))}\leq C(T, \ell)(\|\omega_{0, 3}\|_{L^p\cap L^1(\D)}^2+|\gamma_0|^2)~~(p'=\min\{p, \frac{4}{3}\}),
\end{equation}
with $p^*$ and $\alpha$ given in Theorem \ref{lem-a4-3}.
}
\end{thm}


When $p=+\infty$, the existence and uniqueness of weak solutions to problem \eqref{eu} can be established in the sense of Yudovich as follows.

\begin{thm}[Weighted uniqueness of Yudovich type]\label{uniquess}
For any helical function  $\omega_{0,3}\in L^{\infty}\cap L^1(\D)$, let $u_0=\Bs[\omega_{0, 3}]+\gamma_1 H(x) $ be the initial velocity with any prescribed constant $\gamma_1$. Then there exists a global and helical zero-swirl weak solution $u=\Bs[\omega_3]+\gamma_1 H(x)$ with the same constant $\gamma_1$ as above for  problem \eqref{eu}  such that, for every $T>0$,
\[
\omega_3\in L^\infty(0,T;L^{\infty}\cap L^1(\D)).
\]
If, in addition,
\begin{equation}\label{a-2-012}
\ang r\omega_{0,3}\in L^{\infty}\cap L^1(\D),~~
\ang r=(1+r^2)^{1/2},
\end{equation}
then this solution is unique among normalized helical zero-swirl weak solutions with the same initial datum and the same constant $\gamma_1$,  which satisfy
\begin{equation}\label{a-2-013}
\ang r\omega_3\in L^\infty(0,T;L^{\infty}\cap L^1(\D)).
\end{equation}
\end{thm}




\section{Auxiliary elliptic problem with Dirichlet boundary condition}\label{a-iv}

Now we are in a position to work on the Biot-Savart law of helical version, which is also involved in the solvability of system \eqref{a-1-005s} with \eqref{BC} under the assumption of helical symmetry. 

For this purpose, we first introduce the following auxiliary elliptic problem for any $f\in L^p\cap L^1(\D)$, and then obtain  the existence, uniqueness and regularity of solution $\psi$ based on the technique of the cylindrical spectral expansion introduced in Section \ref{a-ii}, \emph{i. e.},
\begin{equation}\label{a-3-004}
	\begin{cases}
		-\Delta \psi=f,~~~~~~~~~~~~~ x\in \D,\\
		\nabla_{x'}\psi=o(|x'|),~~~~\text{as}~~|x'|\to +\infty,\\
		\psi=0,~\qquad~~~~~~~~~~  x\in\partial\D,
	\end{cases}
\end{equation}
where $x'=(x_1, x_2), \Delta=\sum\limits_{i=1}^{3}\partial_i^2$, and the terms $o(|x'|)$ mean that $o(|x'|)/|x'|\to 0$ as $|x'|\to +\infty$ when $f\in C_0^{\infty}(\overline{\D})$. The general natural far-fields conditions as $|x'|\to\infty$ for the well-posedness of problem \eqref{a-3-004} are further illustrated in Remark \ref{lem-a3-2} and Remark \ref{lem-a3-211}.


\subsection{Unweighted inhomogeneous term}\label{a-iv-I}

In the following subsection, we will focus on the existence and uniqueness of smooth solution to problem \eqref{a-3-004}, which is stated as:
\begin{thm}\label{lem-a3-1} {\bf (Well-posedness)}  {\it
	When  $f=\bpi_3(f)\in L^p\cap L^1(\D)$, problem \eqref{a-3-004} has a unique smooth solution $\psi=\boldsymbol{L}[f]$ (\textbf{mod} $\ln(r/\ell), (r-\ell^2 r^{-1})\cos\theta, (r-\ell^2 r^{-1})\sin\theta$), which satisfies
    \begin{equation}\label{a-3-017}
    \|\boldsymbol{L}[f]\|_{W^{2, \alpha}(\D)}\leq C(\ell, \alpha)\|f\|_{L^{\alpha}(\D)}~(1<\alpha\leq p).
    \end{equation} 
}
\end{thm}

\begin{proof} We first consider the  case $f\in C_{0}^{\infty}(\overline{\D})$. The proof is divided into the following five steps.

{\bf Step 1. Fourier expansion in $(\theta, x_3)$ directions.}

Using the notations in \eqref{a-3-li-001}-\eqref{a-3-li-004}, $\psi$ can be written formally as
\begin{equation}\label{a-3-006}
\psi=:\bpi_1(\psi)(r)+\bpi_2(\psi)(x')+\bpi_3(\psi)(x).
\end{equation}
Here we use the notations in \eqref{a-3-li-004},
set $\psi_1:=\bpi_1(\psi)(r)$, $\psi_2^{ki}:=\bpi_2^{ki}(\psi)(r)$ and $\psi_3^{ni}:=\bpi_3^{ni}(\psi)(x')$. Then the projected equations are written as
\begin{equation}\label{a-3-li-005}\begin{cases}
    -\partial_r^2\psi_1-\frac{1}{r}\partial_r\psi_1=0,~~r>\ell,\\[2mm]
    \partial_r\psi_1(r)=o(|x'|),~~\text{as}~~r\to\infty,\\[2mm]
    \psi_1(\ell)=0,
\end{cases} 
\end{equation}
and
\begin{equation}\label{a-3-007}\begin{cases}
    -\partial_r^2\psi_2^{ki}-\frac{1}{r}\partial_r\psi_2^{ki}+\frac{k^2}{r^2}\psi_2^{ki}=0,~~r>\ell,\\[2mm]
    \partial_r\psi_2^{ki}(r)=o(|x'|),~~\text{as}~~r\to\infty,\\[2mm]
    \psi_2^{ki}(\ell)=0,
\end{cases}
\end{equation}
and
\begin{equation}\label{a-3-008}\begin{cases}
    -\Delta_{x'}\psi_3^{ni}+n^2\psi_3^{ni}=\bpi_3^{ni}(f)(x'):=f_n^i(x'),~~x'\in\O_{\ell},\\[2mm]
    \nabla_{x'}\psi_3^{ni}=o(|x'|),~~\text{as}~~r\to\infty,\\[2mm]
    \psi_3^{ni}=0,~~|x'|=\ell.
\end{cases}
\end{equation}\vskip 0.2cm

{\bf Step 2. Solvability of $\bpi_1(\psi)$ and  $\bpi_2(\psi)$.}

Problem \eqref{a-3-li-005} can be solved directly by means of the standard theory of ordinary differential equation and one has
\begin{equation}\label{a-3-009}
\bpi_1(\psi)(r)=c_1 \ln(r/\ell)~~(\forall~ c_1\in\mathbb{R}).
\end{equation}


In the similar way, it is solved that for problem \eqref{a-3-007} that
\begin{equation}\label{a-3-009-1}
\bpi_2^{ki}(\psi)(r)=\delta_{k}^1 c_2^i(r-\ell^2 r^{-1}) (i=1, 2)~~(\forall c_2^i\in\mathbb{R}).
\end{equation}

{\bf Step 3. Solvability of $\bpi_3(\psi)$.}

As for problem \eqref{a-3-008}, further expansion in $\theta$ gives the usual Green representation in terms of $I_m(nr)$ and $K_m(nr)$ from Lemma \ref{lem-a2-10}, which is written as 
\begin{equation}\label{a-3-010}\begin{aligned}
\bpi_3(\psi)(x):=\boldsymbol{L}[f]&=\sum\limits_{n=1}^{+\infty}(\bpi_3^{n1}(\psi)(x')\cos(n x_3)+\bpi_3^{n2}(\psi)(x')\sin(n x_3))\\[2mm]
&:=\sum\limits_{n=1}^{+\infty}(\psi_3^{n1}(x')\cos(n x_3)+\psi_3^{n2}(x')\sin(n x_3)),
\end{aligned}
\end{equation}
and 
\begin{equation}\label{a-3-li-006}\begin{aligned}
\psi_{3}^{ni}(x')&=\bpi_1(\psi_3^{ni})(r)+\bpi_2(\psi_3^{ni})(x')\\
:&=\psi_{n0}^{i}(r)+\sum\limits_{m=1}^{+\infty}\left(\psi_{nm}^{i1}(r)\cos(m\theta)+\psi_{nm}^{i2}(r)\sin(m\theta)\right) ~(i=1, 2),
\end{aligned}
\end{equation}
where
\begin{equation}\label{a-3-li-009}\begin{cases}
    \psi_{n0}^i(r)=I_0(nr)\int_{r}^{+\infty}sf_{n0}^{i}(s)K_0(ns)ds+K_0(nr)\int_{\ell}^{r}sf_{n0}^{i}(s)I_0(ns)ds\\[1mm]
    ~~~~~~~~~~~~~~~~-\frac{I_0(n\ell)K_0(nr)}{K_0(n\ell)}\int_{\ell}^{+\infty}sf_{n0}^{i}(s)K_0(ns)ds,\\[2mm]
    \psi_{nm}^{ij}(r)=I_{m}(nr)\int_{r}^{+\infty}sf_{nm}^{ij}(s)K_m(ns)ds+K_m(nr)\int_{\ell}^{r}sf_{nm}^{ij}(s)I_m(ns)ds\\[1mm]
    ~~~~~~~~~~~~~~~~-\frac{I_m(n\ell)K_m(n r)}{K_m(n\ell)}\int_{\ell}^{+\infty}sf_{nm}^{ij}(s)K_m(ns)ds~~(j=1, 2).
\end{cases}
\end{equation}

{\bf Step 4. Estimates of $\psi$.}

With respect to  estimate \eqref{a-3-017},  due to the assumption that $f\in C_0^{\infty}(\overline{\D})$ and Remark \ref{lem-a3-2} below, it is derived from testing problem \eqref{a-3-008} with $|\psi_3^{ni}|^{\alpha-2}\psi_3^{ni}$ that
\begin{equation*}\begin{aligned}
&(\alpha-1)\int_{\O_{\ell}}|\psi_3^{ni}|^{\alpha-2}|\nabla_{x'}\psi_3^{ni}|^2 dx'+n^2\int_{\O_{\ell}}|\psi_3^{ni}|^{\alpha} dx'\\
\leq& \int_{\O_{\ell}}|f_n^i||\psi_3^{ni}|^{\alpha-1}dx'\leq \|f_n^i\|_{L^{\alpha}(\O_{\ell})}\|\psi_3^{ni}\|_{L^{\alpha}(\O_{\ell})}^{\alpha-1}\\
\leq &\|f\|_{L^{\alpha}(\D)}\|\psi_3^{ni}\|_{L^{\alpha}(\O_{\ell})}^{\alpha-1}~(1<\alpha\leq p),~~(i=1, 2).
\end{aligned}
\end{equation*}
Combining this with \eqref{a-3-010} leads to
\begin{equation}\label{a-3-028}
\|\boldsymbol{L}[f]\|_{L^{\alpha}(\D)}\leq \sum\limits_{i=1}^{2}\sum\limits_{n=1}^{+\infty}\|\psi_3^{ni}\|_{L^{\alpha}(\O_{\ell})}\leq 2\|f\|_{L^{\alpha}(\D)}~(1<\alpha\leq p).
\end{equation}
Therefore, the estimate \eqref{a-3-017} comes from \eqref{a-3-028}, Theorem 9.11 (interior estimate) and Theorem 9.13 (estimate near boundary $\partial\D$) in \cite{GT}.

A standard smooth-approximation argument extends the estimates to general $f\in L^p\cap L^1(\D)$ and we finally complete the proof of Theorem  \ref{lem-a3-1}.
\end{proof}


\begin{rem}\label{lem-a3-2} (\textbf{Uniqueness in modulo sense}) {\it Under the assumption in Theorem \ref{lem-a3-1}, it derives from \eqref{a-3-006}, \eqref{a-3-009}, \eqref{a-3-009-1}, \eqref{a-3-010}-\eqref{a-3-li-009} and iii) in Lemma \ref{lem-a2-10} that when $\nabla_{x'}\psi=o(|x'|)$ as $|x'|\to\infty$, the following behavior stands
\begin{equation}\label{a-3-015}
    \bpi_3(\psi)=O(\frac{1}{|x'|^2}),~~\ \ \ \ \ \nabla_{x'}\bpi_3(\psi)=O(\frac{1}{|x'|^{2+}}),
\end{equation}
where $O(s)$ means that $O(s)/s$ is bounded as $s\to 0$.}

\end{rem}

\begin{rem}\label{lem-a3-21} {\textbf{(Free basis of homogeneous problem)}}{\ \it   Tracking the proof process of Theorem \ref{lem-a3-1}, the general locally integrable solution (to be smooth by the theory of elliptic equations) of the following homogeneous elliptic problem
\begin{equation*}\begin{cases}
-\Delta\psi_h=0, ~~x\in\D,\\
\mathbb{B}\psi_h=0,~~x\in\partial\D,
\end{cases}
\end{equation*}
with suitable far-fields constraints as $|x'|\to\infty$ and $\mathbb{B}=I$ or $\mathbb{B}=\partial_{\boldsymbol{n}}$, has the form as
\begin{equation*}
\psi_h=\bpi_1(\psi_h)+\bpi_2(\psi_h)+\bpi_3(\psi_h).
\end{equation*} 
Moreover, it can be classified into the following cases, based on the distinct behaviors of the boundary $\partial\mathcal{D}$ and the far‑field conditions:
\begin{enumerate}
    \item $\mathbb{B}=I, \psi_h=o(|x'|)~~\text{or}~~\nabla_{x'}\psi_h=o(1)~~\text{as}~~|x'|\to\infty$:
    \begin{equation*}
        \bpi_1(\psi_h)=c_1\ln (r/\ell),~~\bpi_2(\psi_h)=\bpi_3(\psi_h)=0;
    \end{equation*}

    \item $\mathbb{B}=I, \psi_h=o(|x'|^2)~~\text{or}~~\nabla_{x'}\psi_h=o(|x'|)~~\text{as}~~|x'|\to\infty$:
    \begin{equation*}
        \bpi_1(\psi_h)=c_1\ln (r/\ell),~~\bpi_2(\psi_h)=(r-\ell^{2}r^{-1})(c_2^1\cos\theta+c_2^2\sin\theta),~~\bpi_3(\psi_h)=0;
    \end{equation*}

    \item $\mathbb{B}=\partial_{\boldsymbol{n}}, \psi_h=o(|x'|)~~\text{or}~~\nabla_{x'}\psi_h=o(1)~~\text{as}~~|x'|\to\infty$:
    \begin{equation*}
        \bpi_1(\psi_h)=c_1,~~\bpi_2(\psi_h)=\bpi_3(\psi_h)=0;
    \end{equation*}

     \item $\mathbb{B}=\partial_{\boldsymbol{n}}, \psi_h=o(|x'|^2)~~\text{or}~~\nabla_{x'}\psi_h=o(|x'|)~~\text{as}~~|x'|\to\infty$:
    \begin{equation*}
        \bpi_1(\psi_h)=c_1,~~\bpi_2(\psi_h)=(r+\ell^2r^{-1})(c_2^1\cos\theta+c_2^2\sin\theta),~~\bpi_3(\psi_h)=0,
    \end{equation*}
\end{enumerate}
for arbitrary  constants $c_{*}^{\dagger}$. The far-fields condition $\nabla_{x'}\psi_h=o(|x'|)$ excludes precisely those harmonic functions exhibiting a growth of order strictly greater than one in $r$ as $r\to+\infty$.
}
\end{rem}

\begin{rem}\label{lem-a3-211} {\textbf{(Natural far-fileds condition)}}{\ \it   Based on Theorem \ref{lem-a3-1}, Remark \ref{lem-a3-2} and Remark \ref{lem-a3-21}, we mainly focus on the following problem taking $\psi$ as a pseudo potential of the velocity
\begin{equation}\label{add1}\begin{cases}
-\Delta\psi=f, ~~x\in\D,\\
\nabla_{x'}\psi=o(|x'|),~~\text{as}~~|x'|\to\infty,
\end{cases}
\end{equation}
where  $o(|x'|)$ is determined when $f\in L^p\cap L^1(\D)\cap C_0^{\infty}(\D)$. From Theorem \ref{lem-a3-1} and ii), iv) in Remark \ref{lem-a3-21}, the homogeneous problem of \eqref{add1} (the case $f=0$) has two free bases $\bpi_i(\psi_h) (i=1, 2)$ both for zero-Dirichlet and zero-Neumann boundary conditions. In turn, the natural far-field condition  $u=o(|x'|)$ as $|x'|\to\infty$ serves as a maximal admissible condition to ensure the exact expression of the velocity $u$ in \eqref{a-2-011} and the related integrability \eqref{a-4-033b} and \eqref{a-2-009} in studying the Biot-Savart law, where the free harmonic helical field $H(x)$ shows the first-order influence of the non-simply connected property of the domain $\D$.

}
\end{rem}

\subsection{Weighted inhomogeneous term}
In fact, under the helical symmetry and zero-swirl assumption, the vorticity of Euler equations  \eqref{a-1-001} here has the special form, i.e., $\omega=\omega_3\boldsymbol{\xi}$ in \eqref{a-2-005} with $\omega_3$ satisfying \eqref{a-2-006}. To study the system \eqref{a-1-005s} with the weighted vorticity $\omega=\omega_3\boldsymbol{\xi}$, as the continuation of problem \eqref{a-3-004} with $x_j f$ instead, where $f\in L^p\cap L^1(\D)$, we further consider the following problem
\begin{equation}\label{a-3-040}\begin{cases}
    -\Delta\varphi=x_j f~(j=1, 2),~~x\in\D,\\[2mm]
    \nabla_{x'}\varphi=o(|x'|),~~\text{as}~~|x'|\to\infty,\\[2mm]
    \varphi=0,~~|x'|=\ell.
\end{cases}
\end{equation}
Here, due to the non-homogeneous term $x_j f$, the far-fields condition $\nabla_{x'}\varphi=o(|x'|)$ as $|x'|\to\infty$ in \eqref{a-3-040} arises for the unique solvability of the problem \eqref{a-3-040} according to Remark \ref{lem-a3-2} and Remark \ref{lem-a3-211}. In this situation, based on Theorem \ref{lem-a3-1}, the well-posedness of problem \eqref{a-3-040} can be presented as:


\begin{thm}\label{lem-a3-4} {\bf (Well-posedness and regularity
)} {\it When $f=\bpi_3(f)\in L^p\cap L^1(\D)$, problem \eqref{a-3-040} has a unique solution $\varphi=\boldsymbol{L}[x_j f]$ (\textbf{mod} $\ln(r/\ell), (r-\ell^2 r^{-1})\cos\theta, (r-\ell^2 r^{-1})\sin\theta$), which fulfills
\begin{equation}\label{a-3-036}
    \|\boldsymbol{L}[x_j f]-x_j\boldsymbol{L}[f]\|_{W^{2, \alpha}(\D)}\leq C(\ell, \alpha)\|f\|_{L^{\alpha}(\D)}~~(1<\alpha\leq p).
\end{equation}}
\end{thm}

\begin{proof} Without loss of generality, we only consider the case $j=1$ and $f\in C_0^{\infty}(\overline{\D})$.  By \eqref{a-3-li-001} and \eqref{a-3-li-004}$_1$, one has
\begin{equation}\label{a-3-030}
    x_1 f(x)=x_1\bpi_3(f)(x).
\end{equation} 
Then based on Theorem \ref{lem-a3-1}, ii) in Remark \ref{lem-a3-21} and \eqref{a-3-030}, the solution $\varphi$ can be expressed as
\begin{equation}\label{a-3-031}\begin{aligned}
    \varphi(x)=&\bpi_3(\varphi)(x):=\boldsymbol{L}[x_1 f],\\
    &(\textbf{mod} \ln (r/\ell), (r-\ell^2 r^{-1})\cos\theta, (r-\ell^2 r^{-1})\sin\theta)
    \end{aligned}
\end{equation}
where
\begin{equation}\label{a-3-034}\begin{cases}
    -\Delta \bpi_3(\varphi)=x_1 \bpi_3(f)(x),~~x\in\D,\\[2mm]
   \nabla_{x'}\bpi_3(\varphi)=o(|x'|),~~\text{as}~~|x'|\to\infty,\\[2mm]
    \bpi_3(\varphi)=0,~~|x'|=\ell.
\end{cases}
\end{equation}

 
 
By Remark \ref{lem-a3-2} and {\bf Step 3-Step 4} in the proof of Theorem \ref{lem-a3-1}, $W=\boldsymbol{L}[x_1 f]-x_1 \boldsymbol{L}[f]$ should be a unique solution (in the modulo sense of \eqref{a-3-031}) of the following problem
\begin{equation}\label{a-3-042}\begin{cases}
    -\Delta W=2\partial_1\boldsymbol{L}[f],~~x\in\D,\\[2mm]
    \nabla_{x'}W=o(|x'|),~~\text{as}~~|x'|\to\infty,\\[2mm]
    W=0,~~|x'|=\ell.
\end{cases}
\end{equation}

When $f=\bpi_3(f)\in L^p\cap L^1(\D)$, it yields from Theorem \ref{lem-a3-1} that $\partial_1\boldsymbol{L}[f]=\bpi_3(\partial_1\boldsymbol{L}[f])$ and
\begin{equation*}
\|\partial_1\boldsymbol{L}[f]\|_{L^{\alpha}(\D)}\leq C(\ell, \alpha)\|f\|_{L^{\alpha}(\D)},~~1<\alpha\leq p.
\end{equation*}
Then by Remark \ref{lem-a3-2} and {\bf Step 3-Step 4} in the proof of Theorem \ref{lem-a3-1} that problem \eqref{a-3-042} has a unique solution $W=\bpi_3(W)\in W^{2, \alpha}(\D)$ for $1<\alpha\leq p$ (\textbf{mod} $\ln(r/\ell), (r-\ell^2 r^{-1})\cos\theta, (r-\ell^2 r^{-1})\sin\theta$), which satisfies 
\begin{equation*}
\|W\|_{W^{2, \alpha}(\D)}\leq C(\ell, \alpha)\|\partial_1\boldsymbol{L}[f]\|_{L^{\alpha}(\D)}\leq C(\ell, \alpha)\|f\|_{L^{\alpha}(\D)},~~1<\alpha\leq p.
\end{equation*}
Then $\boldsymbol{L}[x_1 f]=x_1\boldsymbol{L}[f]+W$ is the unique solution (\textbf{mod} $\ln(r/\ell), (r-\ell^2 r^{-1})\cos\theta, (r-\ell^2 r^{-1})\sin\theta$) of problem \eqref{a-3-034} and satisfies  estimate \eqref{a-3-036}. Finally, we complete the proof of Theorem \ref{lem-a3-4}.
\end{proof}

\begin{rem}\label{lem-a3-6} ({\bf The operator $\boldsymbol{L}$}) {\it Hereafter, for any $f=\bpi_3(f)\in L^p\cap L^1(\D)$, we always denote the solutions of problem \eqref{a-3-004} and problem \eqref{a-3-040} as
\begin{equation*}
    \psi=\boldsymbol{L}[f],~~\varphi=\boldsymbol{L}[x_j f].
\end{equation*}

All the possible free terms $\ln(r/\ell), (r-\ell^2 r^{-1})\cos\theta, (r-\ell^2 r^{-1})\sin\theta$ in $\psi$ (see Theorem \ref{lem-a3-1}) and $\varphi$ (see Theorem \ref{lem-a3-4}) will be uniquely determined in the case of helical symmetry when establishing the Biot-Savart law in Section \ref{a-v} (see Theorem \ref{lem-a4-3}).
}    
\end{rem}

\section{Auxiliary elliptic problem with Neumann boundary condition}\label{a-v1}
To deal with the estimate of the pressure term, we should consider the following elliptic problem with homogeneous Neumann boundary as
\begin{equation}\label{a-li-3-024}\begin{cases}
-\Delta \psi=f,~~x\in\D,\\
\psi=o(|x'|),~~\text{as}~~|x'|\to +\infty,\\
\nabla \psi\cdot\boldsymbol{n}=0,~~x\in\partial\D,
\end{cases}
\end{equation}
for helical function $f\in L^q\cap L^1(\D)$ with $1<q<+\infty$. Here, the far-fields condition $\psi=o(|x'|)$ as $|x'|\to +\infty$ is due to Remark \ref{lem-a3-211} since we treat the pressure and the velocity as the same order in the far-fields for the sake of  uniqueness.

Based on Theorem \ref{lem-a3-1} and Remark \ref{lem-a3-21}, when the helical function $f\in C_0^{\infty}(\overline{\D})$, the unique solution $\psi$ (up to a constant) of problem \eqref{a-li-3-024} can be expressed as
\begin{equation}\label{a-li-3-025}
\psi:=\bpi_1(\psi)(r)+\bpi_2(\psi)(x')+\bpi_3(\psi)(x).
\end{equation}
Here, with respect to $\bpi_1(\psi)(r)$, similar to \eqref{a-3-li-005} and  \eqref{a-3-009}, one has
\begin{equation}\label{a-li-3-026}\begin{aligned}
\bpi_1(\psi)(r)=&-\int_{\ell}^{r}\frac{d\zeta}{\zeta}\int_{\ell}^{\zeta}sf_{00}(s)ds\\
=&\int_{\ell}^{r}\frac{d\zeta}{\zeta}\int_{\zeta}^{+\infty}sf_{00}(s)ds~~(\text{if}~~\iiint_{\D}fdx=0).
\end{aligned}
\end{equation}

With respect to $\bpi_2(\psi)$, since $\bpi_2(f)=0$ due to \eqref{a-2-0030} in Lemma \ref{lem-a3-0}, as \eqref{a-3-009-1}, one has
\begin{equation}\label{a-li-3-027}
\bpi_2(\psi)(x')=0.
\end{equation}

With respect to $\bpi_3(\psi)(x)$, it derives from \eqref{a-3-010}-\eqref{a-3-li-009} that
\begin{equation}\label{a-li-3-029}
\bpi_3(\psi)=\sum\limits_{n=1}^{+\infty}(\psi_3^{n1}(x')\cos(nx_3)+\psi_3^{n2}(x')\sin(nx_3)),
\end{equation}
with
\begin{equation}\label{a-li-3-030}
\psi_3^{ni}(x')=\psi_{n0}^i(r)+\sum\limits_{kk=1}^{+\infty}(\psi_{nk}^{i1}(r)\cos(k\theta)+\psi_{nk}^{i2}(r)\sin(k\theta)),    
\end{equation}
and
\begin{equation}\label{a-li-3-031}\begin{cases}
    \psi_{n0}^i(r)=I_0(nr)\int_{r}^{+\infty}sf_{n0}^{i}(s)K_0(ns)ds+K_0(nr)\int_{\ell}^{r}sf_{n0}^{i}(s)I_0(ns)ds\\[1mm]
    ~~~~~~~~~~~~~~~~-\frac{I_0'(n\ell)K_0(nr)}{K_0'(n\ell)}\int_{\ell}^{+\infty}sf_{n0}^{i}(s)K_0(ns)ds,\\[2mm]
    \psi_{nm}^{ij}(r)=I_{m}(nr)\int_{r}^{+\infty}sf_{nm}^{ij}(s)K_m(ns)ds+K_m(nr)\int_{\ell}^{r}sf_{nm}^{ij}(s)I_m(ns)ds\\[1mm]
    ~~~~~~~~~~~~~~~~-\frac{I_m'(n\ell)K_m(n r)}{K_m'(n\ell)}\int_{\ell}^{+\infty}sf_{nm}^{ij}(s)K_m(ns)ds~~(j=1, 2),
\end{cases}
\end{equation}

Following the estimates in Theorem \ref{lem-a3-1} and Remark \ref{lem-a3-2}, from \eqref{a-li-3-025}-\eqref{a-li-3-031}, the well-posedness of problem \eqref{a-li-3-024} can be expressed as
\begin{thm}\label{lem-a5-10} {\it When helical function $f\in L^p\cap L^1(\D)$ and $\iiint_{\D}f dx=0$, problem \eqref{a-li-3-024} has a unique solution (\textbf{up to constants}) as
\begin{equation}\label{a-li-3-032}
\psi(x):=\boldsymbol{H}_0[f]=\bpi_1(\psi)+\bpi_3(\psi),
\end{equation}
with the notations given in \eqref{a-li-3-026}-\eqref{a-li-3-031} respectively. Moreover, the following estimates stand:
\begin{equation}\label{a-li-3-033}\begin{cases}
\|r\nabla\bpi_1(\psi)\|_{L^{\infty}(\O_{\ell})}+\|\nabla^2\bpi_1(\psi)\|_{L^{\alpha}(\O_{\ell})}\leq C(\ell, \alpha)\|f\|_{L^p\cap L^{1}(\D)},~~1<\alpha\leq p,\\[2mm]
\|\bpi_3(\psi)\|_{W^{2,\alpha}(\D)}\leq C(\ell, \alpha)\|f\|_{L^{\alpha}(\D)},~~1<\alpha\leq p.
\end{cases}
\end{equation}
}    
\end{thm}

\begin{proof} Since the proof is very similar to the proof in Theorem \ref{lem-a3-1}, we neglect the proof details here.
\end{proof}

In addition, for later use, we consider the following elliptic problem
\begin{equation}\label{a-Li-3-11}\begin{cases}
    -\Delta\varphi=\frac{1}{r}\partial_r f,~~x\in\D,\\
    \varphi=o(|x'|),~~\text{as}~~|x'|\to+\infty,\\
    \nabla\varphi\cdot\boldsymbol{n}=\frac{1}{\ell}f,~~x\in\partial\D.
\end{cases}
\end{equation}

\begin{thm}\label{lem-a5-11}  {\it When helical function $f\in C(\overline{\D})\cap L^q(\D)\cap L^1(\D)$ with $1<q<+\infty$, problem \eqref{a-Li-3-11} has a unique solution (\textbf{up to a constant})
\begin{equation}\label{a-Li-3-012}
    \varphi:=\boldsymbol{H}_{com}[f]=\bpi_1(\varphi)+\bpi_3(\varphi),
\end{equation}
which satisfies
\begin{equation}\label{a-Li-3-013}
\|\frac{1}{r^2}\bpi_1(\varphi)\|_{L^{q}(\D)}+\|\nabla\bpi_1(\varphi)\|_{L^q(\D)}+\|\sqrt{1+|x'|^2}\bpi_3(\varphi)\|_{W^{1, q}(\D)}\leq C(\ell, q)\|f\|_{L^q(\D)}.
\end{equation}

Moreover, when $\frac{f}{r^2}\in L^{q}(\D)$, one has
\begin{equation}\label{a-Li-3-0130}
\|r^{-2.1}\bpi_1(\varphi)\|_{L^{q}(\D)}+\|r^{-1}\partial_r\bpi_1(\varphi)\|_{L^{q}(\D)}+\|\bpi_3(\varphi)\|_{W^{1, q}(\D)}\leq C(\ell, q)\|\frac{f}{r^2}\|_{L^q(\D)}.
\end{equation}
}
\end{thm}

\begin{proof} Since $f$ is helical symmetry, $\bpi_2(f)=0$ due to \eqref{a-2-0030}. It derives from problem \eqref{a-Li-3-11} that
\begin{equation*}\begin{cases}
    -\partial_r^2\bpi_1(\varphi)-\frac{1}{r}\partial_r\bpi_1(\varphi)=\frac{1}{r}\partial_r\bpi_1(f),~~r>\ell,\\
    \bpi_1(\varphi)(r)=o(|x'|),~~\text{as}~~r\to+\infty,\\
    \partial_r\bpi_1(\varphi)(\ell)=-\frac{1}{\ell}\bpi_1(f)(\ell),
\end{cases}
\end{equation*}
This yields that
\begin{equation}\label{a-Li-3-014}
\bpi_1(\varphi)=-\int_{\ell}^r \frac{1}{s}\bpi_1(f)(s)ds.
\end{equation}

In the same way, it derives from  problem \eqref{a-Li-3-11} that 
\begin{equation}\label{a-Li-3-015}\begin{cases}
    -\Delta\bpi_3(\varphi)=\frac{1}{r}\partial_r\bpi_3(f),~~x\in\D,\\
\bpi_3(\varphi)=o(|x'|),~~\text{as}~~|x'|\to+\infty,\\
\nabla\bpi_3(\varphi)\cdot\boldsymbol{n}=\frac{1}{\ell}\bpi_3(f),~~x\in\partial\D,
\end{cases}
\end{equation}

To solve problem \eqref{a-Li-3-015}, we first consider the following problem
\begin{equation}\label{a-Li-3-016}\begin{cases}
    -\Delta \varphi_D=\frac{1}{r^2}\bpi_3(f),~~x\in\D,\\
    \varphi_D=o(|x'|),~~\text{as}~~|x'|\to+\infty,\\
    \varphi_D=0,~~x\in\partial\D.
\end{cases}
\end{equation}
Then, similar to Theorem \ref{lem-a3-1},  problem \eqref{a-Li-3-016} has a unique solution $\varphi_D=\bpi_3(\varphi_D)\in W^{2, q}(\D)$ and
\begin{equation}\label{a-Li-3-017}
\|(1+r^2)\varphi_D\|_{W^{2, q}(\D)}\leq C(\ell, q)\|f\|_{L^q(\D)}.
\end{equation}
Combining \eqref{a-Li-3-016}-\eqref{a-Li-3-017} with Remark \ref{lem-a3-2} and iii) in Remark \ref{lem-a3-21} yields that $$\bpi_3(\varphi)=r\partial_r\varphi_D+2\boldsymbol{H}_0[\partial_r^2\varphi_D+\frac{1}{r}\partial_r\varphi_{D}+\frac{1}{r^2}\partial_{\theta}^2\varphi_D+\frac{1}{r^2}\bpi_3(f)]$$ is the unique solution (up to constants) of problem \eqref{a-Li-3-015} and 
\begin{equation}\label{a-Li-3-018}
\|\sqrt{1+r^2}\bpi_3(\varphi)\|_{W^{1, q}(\D)}\leq C(\ell, q)\|f\|_{L^q(\D)}
\end{equation}

The estimate \eqref{a-Li-3-013} comes directly from \eqref{a-Li-3-012}, \eqref{a-Li-3-014} and \eqref{a-Li-3-018}. The estimate \eqref{a-Li-3-0130} can be obtained following the proof process. Finally, we complete the proof of Theorem \ref{lem-a5-11}.
\end{proof}

\section{Biot-Savart law}\label{a-v}
In our paper, the Biot-Savart law is crucial to consider the well-posedness of problem \eqref{eu} in the case of helical symmetry without swirl in $\D$. Mathematically, we consider the well-posedness of the following problem
\begin{equation}\label{a-4-003}
	\begin{cases}
		\nabla\times u=\omega:=\boldsymbol{\xi}\omega_3,~~x\in\D,\\
        \nabla\cdot u=0,~~x\in\D,\\
        x_1 u_1+x_2 u_2=0,~~x\in \partial\D,\\
        u(x)=o(|x'|),~~\text{as}~~ |x'|\to \infty
	\end{cases}
\end{equation}
for any helical function $w_3\in L^p\cap L^1(\D)$. 

\subsection{Solvability of normalized \texorpdfstring{$\bpi_0(u)$}{pi0(u)}}\label{a-V-0I}
Since $\omega_3$ is helical, we easily know that $\bpi_2(\omega_3)=0$ due to \eqref{a-2-0030} in Lemma \ref{lem-a3-0}, which implies that $\bpi_0(\omega_3)=\bpi_1(\omega_3).$ Therefore, we first consider the following normalized problems of $\bpi_0(u)$ (in the sense that $\bpi_0(u)=o(1)$ as $|x'|\to\infty$)
\begin{equation}\label{a-4-003-01}
	\begin{cases}
		\nabla\times \bpi_0(u)=\boldsymbol{\xi}\bpi_1(\omega_3),~~x\in\D,\\
        \nabla\cdot \bpi_0(u)=0,~~x\in\D,\\
        x_1 \bpi_0(u_1)+x_2 \bpi_0(u_2)=0,~~x\in \partial\D,\\
        \bpi_0(u)(x)=o(1),~~\text{as}~~ |x'|\to \infty.
	\end{cases}
\end{equation}

It derives directly from \eqref{a-4-003-01} that
\begin{equation*}
\bpi_0(u_3)=-\frac{1}{4\pi^2}\iiint_{\O_r\times\mathbb{T}}\omega_3 dx (r\geq \ell),
\end{equation*}
and
\begin{equation*}
(\bpi_0(u_1), \bpi_0(u_2))=(\frac{x_2}{r^2}, -\frac{x_1}{r^2})(\frac{1}{4\pi^2}\iiint_{\O_r\times\mathbb{T}}\omega_3 dx+c_0) (r\geq \ell),
\end{equation*}
where $c_0$ is a free constant.

Combing these two formula yields the unique zero-swirl solution to problem \eqref{a-4-003-01} is 
\begin{equation}\label{a-4-003-02}
\bpi_0(u)=\frac{1}{4\pi^2}H(x)\iiint_{\O_{r}\times\mathbb{T}}\omega_3 dy~(r\geq \ell),
\end{equation}
for $H(x)$ defined in \eqref{harmonic}.

\subsection{The exact boundary value problem associated with \texorpdfstring{$\bpi_3(u)$}{pi3(u)}}\label{a-v-I}

Motivated by the elliptic theory established in Section \ref{a-iv}, we first need to find a vector-valued helical function $\Phi=(\Phi_1, \Phi_2, \Phi_3)$ ({\bf up to constant vectors}), which satisfies
\begin{equation}\label{a-4-004}\begin{cases}
    -\Delta\Phi=\boldsymbol{\xi}\bpi_3(\omega_3),~~x\in\D,\\
\nabla_{x'}\Phi=o(|x'|),~~|x'|\to\infty,\\
    (x_1, x_2, 0)\cdot(\nabla\times\Phi)=0,~~x\in\partial\D,\\
    \nabla\cdot\Phi=0,~~x\in\partial\D.
\end{cases}
\end{equation}
Here, the last condition on $\partial\D$ is to assure the incompressibility of $\Phi$ in $\D$ such that $u=\nabla\times\Phi$ is a solution of the problem \eqref{a-4-003} when $\boldsymbol{\xi}\omega_3$ is replaced by $\boldsymbol{\xi}\bpi_3(\omega_3)$. The far-fields condition as $|x'|\to\infty$ is motivated by problem \eqref{a-3-040} and Theorem \ref{lem-a3-4}.


Based on Theorem \ref{lem-a3-4} and Remark \ref{lem-a3-6}, we want to find a solution $\Phi$ of problem \eqref{a-4-004} as
\begin{equation}\label{a-4-004-1}
\Phi=\boldsymbol{L}[\omega]+\hat\Phi:=\boldsymbol{L}[\omega]+(\hat\Phi_1, \hat\Phi_2, 0)
,
\end{equation}
where $\hat\Phi_i=\bpi_3(\hat\Phi_i) (i=1, 2)$ is a correct term to convert the zero-Dirichlet boundary condition of $\boldsymbol{L}[\omega]$ to the boundary condition of $\Phi$ in \eqref{a-4-004} decided by the degree of freedom of problem \eqref{a-4-004}. 
Using the notations in \eqref{a-3-li-001}, \eqref{a-3-006}, \eqref{a-3-009}-\eqref{a-3-li-006}, \eqref{a-3-li-009},  $\hat\Phi$ in \eqref{a-4-004-1} can be expressed as for $i=1, 2,$ 
\begin{equation}\label{a-4-006}\begin{cases}
\Phi_i=\bpi_3(\Phi_i)=\sum\limits_{n=1}^{+\infty}(\bpi_{3, n}^{1}(\Phi_i)\cos(n x_3)+\bpi_{3, n}^{2}(\Phi_i)\sin(n x_3)),\\
\hat\Phi_i=\bpi_3(\hat\Phi_i)=\sum\limits_{n=1}^{+\infty}(\bpi_{3, n}^{1}(\hat\Phi_i)\cos(n x_3)+\bpi_{3, n}^{2}(\hat\Phi_i)\sin(n x_3)),
\end{cases}
\end{equation}
where
\begin{equation}\label{a-4-007}\begin{aligned}
    \bpi_{3, n}^{j}(\hat\Phi_i)=&\bpi_{3, n0}^{j}(\hat\Phi_i)(r)+\sum\limits_{m=1}^{+\infty}(\bpi_{3, nm}^{j1}(\hat\Phi_i)(r)\cos(m\theta)+\bpi_{3, nm}^{j2}(\hat\Phi_i)(r)\sin(m\theta))\\
=&c_{3i, n0}^{j}K_0(nr)+\sum\limits_{m=1}^{+\infty}(c_{3i, nm}^{j1}\cos(m\theta)+c_{3i, nm}^{j2}\sin(m\theta))K_m(nr) (j=1, 2).
\end{aligned}
\end{equation}
Here, motivated by Remark \ref{lem-a3-21}, $c_{*}^{\dagger}$ in \eqref{a-4-007} are candidate constants for the satisfactory of the boundary conditions on $\partial\D$ in problem \eqref{a-4-004}. Using the notation in \eqref{a-4-004-1}, it is noticed that when all these constants vanish,  $\hat\Phi=0$ and $\Phi=\boldsymbol{L}[\omega]$.

\begin{rem}\label{lem-a4-2}  {\it We point out that, as shown in Remark \ref{lem-a3-2}, under the far-fields condition in problem \eqref{a-4-004} and iv) in Lemma \ref{lem-a2-10},  the possible combinations of $r^k (k\geq 2) , I_0(nr), I_m(nr)$ in $\bpi_2^{kj}(\hat\Phi_i), \bpi_1\circ\bpi_3^{nj}(\hat\Phi_i)$ and $\bpi_2^{ml}\circ\bpi_3^{nj}(\hat\Phi_i)$ in \eqref{a-4-007} are eliminated automatically.} 
\end{rem}


It derives from \eqref{a-4-004}$_3$-\eqref{a-4-004}$_4$ and \eqref{a-4-004-1} that
\begin{equation}\label{a-4-012}\begin{cases}
x_1\partial_3\bpi_3(\Phi_2)-x_2\partial_3\bpi_3(\Phi_1)=0,~~x\in\partial\D,\\[2mm]
\partial_1\bpi_3(\Phi_1)+\partial_2\bpi_3(\Phi_2)=0,~~x\in\partial\D.
\end{cases}
\end{equation}
Candidate constants $c_{*}^{\dagger}$ in \eqref{a-4-007} can be determined recursively by the controlling identities in \eqref{a-4-012}. 

We obtain from \eqref{a-4-012} that for $n\geq 1$
\begin{equation}\label{a-4-016}\begin{cases}
    D_{1n}(x'):=-\cos\theta\bpi_{3, n}^2(\Phi_2)+\sin\theta\bpi_{3, n}^{2}(\Phi_1)=0,~~|x'|=\ell,\\
    D_{2n}(x'):=\partial_1\bpi_{3, n}^{1}(\Phi_1)+\partial_2\bpi_{3, n}^1(\Phi_2)=0,~~|x'|=\ell,
\end{cases}
\end{equation}
and
\begin{equation}\label{a-4-017}\begin{cases}
    D_{3n}(x'):=\cos\theta\bpi_{3, n}^1(\Phi_2)-\sin\theta\bpi_{3, n}^{1}(\Phi_1)=0,~~|x'|=\ell,\\
    D_{4n}(x'):=\partial_1\bpi_{3, n}^{2}(\Phi_1)+\partial_2\bpi_{3, n}^2(\Phi_2)=0,~~|x'|=\ell,
\end{cases}
\end{equation}

Denote
\begin{equation}\label{a-4-018}
    D_{in}(x')=d_{in0}(r)+\sum\limits_{m=1}^{+\infty}(d_{inm}^1(r)\cos(m\theta)+d_{inm}^2(r)\sin(m\theta)),~~(1\leq i\leq 4).
\end{equation}
The determination of $d_{*}^{\dagger}$ in \eqref{a-4-018} is arranged in Lemma \ref{lem-a-A1} in Appendix \ref{a-A}.

Based on the preparations above, the existence  of problem \eqref{a-4-004} is shown as:
\begin{thm}\label{lem-a4-100} {\bf (Existence)} {\it When $\omega=\boldsymbol{\xi}w_3:=(\omega_1, \omega_2, \omega_3)$ for any helical function $\omega_3\in L^p\cap L^1(\D)$, problem \eqref{a-4-004} has a unique solution $\Phi=\bpi_3(\Phi):=(\Phi_1, \Phi_2, \Phi_3)$, which satisfies
\begin{equation}\label{a-4-005}
    \|\bpi_3(\Phi)-\boldsymbol{\xi}\boldsymbol{L}[\omega_3]\|_{W^{2, p}(\D)}\leq C(\ell, p)\|\omega_3\|_{L^p\cap L^1(\D)}.
\end{equation}
}    
\end{thm}

\begin{proof} The proof is separated into the following several steps.

{\bf Step I: Solvability.}

The solvability of  problem \eqref{a-4-004} is reduced to determine all the unknown constants $c_{*}^{\dagger}$ in \eqref{a-4-007}, which will be obtained from the algebraic equations $d_{+}^{\dagger}=0$ expressed in Lemma \ref{lem-a-A1}.

It is obtained from the constraints $d_{1nm}^{2}=0$, $d_{2nm}^{2}=0$, $d_{3nm}^{1}=0$ and $d_{4nm}^{1}=0$ in \eqref{a-A-001}-\eqref{a-A-006} that
\begin{equation}\label{a-4-019}\begin{cases}
    c_{31, n m-1}^{12}+c_{32, n m-1}^{11}=\frac{2 K_{m+1}(n\ell)}{n K_m(n\ell)(K_{m+1}(n\ell)+k_{m-1}(n\ell))}d_{2nm}^{2*},\\
    c_{31, n m+1}^{12}-c_{32, n m+1}^{11}=\frac{2K_{m-1}(n\ell)}{n K_m(n\ell)(K_{m+1}(n\ell)+k_{m-1}(n\ell))}d_{2nm}^{2*},
\end{cases}
\end{equation}
and
\begin{equation}\label{a-4-020}\begin{cases}
    c_{31, n m-1}^{21}-c_{32, nm-1}^{22}=\frac{2K_{m+1}(n\ell)}{nK_m(n\ell)(K_{m+1}(n\ell)+K_{m-1}(n\ell))}d_{4nm}^{1*},\\
    c_{31, nm+1}^{21}+c_{32, nm+1}^{22}=\frac{2K_{m-1}(n\ell)}{nK_m(n\ell)(K_{m+1}(n\ell)+K_{m-1}(n\ell))}d_{4nm}^{1*}.
\end{cases}
\end{equation}

Meanwhile, from the constraints $d_{2nm}^1=d_{3nm}^{2}=0$ and $d_{1nm}^1=d_{4nm}^2=0$, one has
\begin{equation}\label{a-4-022}\begin{cases}
    c_{31, n m-1}^{11}-c_{32, n m-1}^{12}=\frac{2K_{m+1}(n\ell)}{n K_{m}(n\ell)(K_{m+1}(n\ell)+K_{m-1}(n\ell))}d_{2nm}^{1*},\\
    c_{31, n m+1}^{11}+c_{32, n m+1}^{12}=\frac{2K_{m-1}(n\ell)}{n K_{m}(n\ell)(K_{m+1}(n\ell)+K_{m-1}(n\ell))}d_{2nm}^{1*},
\end{cases}    
\end{equation}
and
\begin{equation}\label{a-4-023}\begin{cases}
    c_{31, n m-1}^{22}+c_{32, n m-1}^{21}=\frac{2K_{m+1}(n\ell)}{n K_{m}(n\ell)(K_{m+1}(n\ell)+K_{m-1}(n\ell))}d_{4nm}^{2*},\\
    c_{31, n m+1}^{22}-c_{32, n m+1}^{21}=\frac{2K_{m-1}(n\ell)}{n K_{m}(n\ell)(K_{m+1}(n\ell)+K_{m-1}(n\ell))}d_{4nm}^{2*}.
\end{cases}    
\end{equation}

In the same way, the constraints $d_{1n1}^{2}=0$, $d_{2n1}^{2}=0$, $d_{3n1}^{1}=0$ and $d_{4n1}^1=0$ imply
\begin{equation}\label{a-4-026}\begin{cases}
    c_{32, n0}^{1}=\frac{K_2(n\ell)}{n K_1(n\ell)(K_0(n\ell)+K_2(n\ell))}d_{2n1}^{2*},\\
    c_{31, n0}^{2}=\frac{K_2(n\ell)}{n K_1(n\ell)(K_0(n\ell)+K_2(n\ell))}d_{4n1}^{1*}.
\end{cases}
\end{equation}

Similarly, the constraints $d_{1n1}^{1}=0$, $d_{2n1}^{1}=0$, $d_{3n1}^{2}=0$ and $d_{4n1}^{2}=0$ yield
\begin{equation}\label{a-4-028}\begin{cases}
    c_{31, n0}^{1}=\frac{K_2(n\ell)}{n K_1(n\ell)(K_0(n\ell)+K_2(n\ell))}d_{2n1}^{1*},\\
    c_{32, n0}^2=\frac{K_2(n\ell)}{n K_1(n\ell)(K_0(n\ell)+K_2(n\ell))}d_{4n1}^{2*}.
\end{cases}
\end{equation}

In addition, combining the constraint $d_{in0}=0 (1\leq i\leq 4)$ with \eqref{a-3-103} in Lemma \ref{lem-a3-0} shows
\begin{equation}\label{a-4-029}\begin{cases}
    c_{31, n1}^{22}-c_{32, n1}^{21}=c_{31, n1}^{12}-c_{32, n1}^{11}=0,\\
    c_{31, n1}^{11}+c_{32, n1}^{12}=c_{31, n1}^{21}+c_{32, n1}^{22}=0.
\end{cases}
\end{equation}

Therefore, $c_{+}^{\dagger}$ in \eqref{a-4-007} can be uniquely determined from $d_{+}^{\dagger}=0$ in \eqref{a-4-019}-\eqref{a-4-029}. Moreover, with Lemma \ref{lem-a3-0}, the monotonicity of $K_{m}(s)$ for $m\geq 0$ shown by i) and vii) in Lemma \ref{lem-a2-10}, one has
\begin{equation}\label{a-4-031}\begin{cases}
    |c_{3i, n0}^{j}|\leq \frac{C\delta_{n}^{1}}{K_n(n\ell)n^{2-\frac{1}{p}}}\|\omega_3\|_{L^p(\D)}~~(n\geq 1; i, j=1, 2),\\
    |c_{3i, nm}^{kj}|\leq \frac{C(\delta_{n-1}^{m}+\delta_{n+1}^m)}{K_n(n\ell)n^{2-\frac{1}{p}}}\|\omega_3\|_{L^p(\D)}~~(n, m\geq 1; i, j, k=1, 2).
\end{cases}
\end{equation}

{\bf Step II: Estimates.}

 Collecting the notations in \eqref{a-4-004-1}-\eqref{a-4-007} with \eqref{a-4-031}, one has
\begin{equation*}\begin{aligned}
    \hat\Phi_i(x)&=(c_{3i, 10}^1\cos(x_3)+c_{3i, 1 0}^{2}\sin(x_3))K_0(r)\\
    &+((c_{3i, 12}^{11}\cos(2\theta)+c_{3i, 12}^{12}\sin(2\theta))\cos(x_3)+(c_{3i, 12}^{21}\cos(2\theta)+c_{3i, 12}^{22}\sin(2\theta))\sin(x_3))K_1(r)\\
    &+\sum\limits_{n=2}^{+\infty}(c_{3i, nn\pm 1}^{11}\cos((n\pm 1)\theta)+c_{3i, nn\pm 1}^{12}\sin ((n\pm 1)\theta))\cos(n x_3)K_n(nr)\\
    &+\sum\limits_{n=2}^{+\infty}(c_{3i, nn\pm 1}^{21}\cos((n\pm 1)\theta)+c_{3i, nn\pm 1}^{22}\sin ((n\pm 1)\theta))\sin (n x_3)K_n(nr)~~(i=1, 2),
\end{aligned}
\end{equation*}
Combining this with \eqref{a-4-031} and vii) in Lemma \ref{lem-a2-10} arrives at
\begin{equation}\label{a-4-033}
\|\hat\Phi_i\|_{L^{p}(\D)}
\leq C(1+\sum\limits_{n=1}^{+\infty}n^{-2})\|\omega_3\|_{L^p(\D)}\leq C\|\omega_3\|_{L^p(\D)}~~(i=1, 2),
\end{equation}
and 
\begin{equation}\label{a-4-0330}
\|\hat\Phi_i\|_{W^{1, q}(\D)}
\leq C(1+\sum\limits_{n=1}^{+\infty}n^{-1-\frac{1}{q}+\frac{1}{p}})\|\omega_3\|_{L^p(\D)}\leq C(p, q)\|\omega_3\|_{L^p(\D)}~~(i=1, 2; 1<q<p),
\end{equation}

In addition, combining \eqref{a-4-033} with the interior elliptic estimates (Theorem 9.11 in \cite{GT}) and $\Delta\hat\Phi_i=0$ yields
\begin{equation}\label{a-4-034}
\|\hat\Phi_i\|_{W^{2, p}(\O_{2\ell}\times\mathbb{T})}\leq C(\ell, p)\|\omega_3\|_{L^p(\D)}.
\end{equation}

It derives from \eqref{a-4-012} that
\begin{equation*}
\cos\theta\Phi_2-\sin\theta\Phi_1=0,~~\partial_r(r(\cos\theta\Phi_1+\sin\theta\Phi_2))=0,~~x\in\partial\D.
\end{equation*}
Combining this with \eqref{a-4-004-1}, problem \eqref{a-4-004}, Theorem \ref{lem-a3-1}, Theorem \ref{lem-a3-4}, Theorem \ref{lem-a5-10} and \eqref{a-4-0330} that 
\begin{equation*}\begin{aligned}
&\|r(cos\theta\Phi_1+\sin\theta\Phi_2)\|_{W^{2, q}((B_{4\ell}\times\O)\times\mathbb{T})}+\|-\sin\theta\Phi_1+\cos\theta\Phi_2\|_{W^{2, q}((B_{4\ell}\times\O)\times\mathbb{T})}\\
\leq& C(\ell, q)\|\omega_3\|_{L^p(\D)}~(1<q<p).
\end{aligned}
\end{equation*}
We can obtain this estimate by considering the zero-Dirichlet and the zero-Neumann problems of $$\eta(x')(-\sin\theta\Phi_1+\cos\theta\Phi_2)~ \text{and}~ \eta(x')(r(\cos\theta\Phi_1+\sin\theta\Phi_2))$$ respectively,  with smooth truncating functions $\eta(x')$ supported the domain $B_{8\ell}\cap \O$. Repeating the process of elliptic estimates again with Sobolev embedding yields
$$\eta(x)(-\sin\theta\Phi_1+\cos\theta\Phi_2)~ ,\eta(x)(r(\cos\theta\Phi_1+\sin\theta\Phi_2))\in W^{1, p}((B_{4\ell}\cap \O)\times\mathbb{T}),$$ 
and we can therefore obtain
\begin{equation*}
\|\hat\Phi_i\|_{W^{2, p}((B_{3\ell}\cap \O)\times\mathbb{T})}\leq \|\Phi_i\|_{W^{2, p}((B_{3\ell}\cap \O)\times\mathbb{T})}+\|\boldsymbol{L}[\omega]_i\|_{W^{2, p}((B_{3\ell}\cap \O)\times\mathbb{T})}\leq C(\ell, p)\|\omega_3\|_{L^{p}\cap L^1(\D)}.
\end{equation*}
Combining this with \eqref{a-4-034} shows
\begin{equation}\label{a-4-013}
\|\hat\Phi_i\|_{W^{2, p}(\D)}\leq C(\ell, p)\|\omega_3\|_{L^{p}\cap L^1(\D)}.
\end{equation}

Thus, using the notation in Remark \ref{lem-a3-6}, the estimate \eqref{a-4-005} comes from \eqref{a-4-004-1} and \eqref{a-4-013}, \eqref{a-3-036}. Finally, we complete the proof of Theorem \ref{lem-a4-100}.\end{proof}

\subsection{Proof of Theorem \ref{lem-a4-3} and Theorem \ref{lem-a2-li-09}}\label{a-v-II}

Based on the results established in Subsection \ref{a-v-I}, the Biot-Savart law in $\D$ with helical symmetry is expressed in Theorem \ref{lem-a4-3} and Theorem \ref{lem-a2-li-09} for different integrability of $\omega=\omega_3\boldsymbol{\xi}$.


\subsubsection{Proof of Theorem \ref{lem-a4-3}}
\begin{proof} The proof is divided into the following four steps.

{\bf Step 1. Existence of $u$.}

It is shown in Theorem \ref{lem-a4-100} that for $\omega=\boldsymbol{\xi}\omega_3$ with any helical function $\omega_3\in L^p\cap L^1(\D)$, problem \eqref{a-4-004} has a solution $\Phi=\bpi_3(\Phi)$ with the form in \eqref{a-4-004-1}-\eqref{a-4-007}, satisfying the estimate \eqref{a-4-005}. Together with \eqref{a-4-005}, the helical symmetry of $\boldsymbol{L}[\omega_3]$ and \eqref{a-2-003}, one has
\begin{equation*}
\nabla\cdot\Phi-\nabla\cdot(\boldsymbol{\xi}\boldsymbol{L}[\omega_3])=\nabla\cdot\Phi\in  L^{p}(\D).
\end{equation*}
Combining this with problem \eqref{a-4-004} and $\nabla\cdot\omega=0$ due to the helical symmetry of $\omega_3$ and \eqref{a-2-003} yields that $\Psi=\nabla\cdot\Phi$ satisfies
\begin{equation*}\begin{cases}
    -\Delta\Psi=0,~~x\in\D,\\
    \Psi\in L^{p}(\D),\\
    \Psi=0,~~x\in\partial\D.
\end{cases}
\end{equation*}
Applying Remark \ref{lem-a3-21} to this problem shows $\Psi=\nabla\cdot\Phi=0$. Therefore, it derives from the problem \eqref{a-4-004} and \eqref{a-4-003-01}-\eqref{a-4-003-02} that 
\begin{equation}\label{a-4-0440}
u:=\frac{1}{4\pi^2}H(x)\iiint_{\O_r\times\mathbb{T}}\omega_3 dx+\nabla\times\Phi
\end{equation}
is a solution of problem \eqref{a-4-003}. The  estimates \eqref{a-4-033b} and \eqref{a-4-033c} come from \eqref{a-4-005}, \eqref{a-3-017} and the Sobolev embedding $W^{1, p}(\D)\hookrightarrow L^{p^*}(\D)$ for the helical symmetric case in Lemma \ref{lem-a3-100}.

{\bf Step 2. Vanishing of helical swirl.} 

First, we claim that under the assumptions in Theorem \ref{lem-a4-100}, the solution $\Phi$ of problem \eqref{a-4-004} given in Theorem \ref{lem-a4-100} (also see \eqref{a-4-004-1}-\eqref{a-4-007}) satisfies 
\begin{equation}\label{a-4-035}
\boldsymbol{\xi}\cdot (\nabla\times\Phi)=0,~~x\in\partial\D.
\end{equation} 

Based on \eqref{a-4-006}-\eqref{a-4-007} and $\Phi=\bpi_3(\Phi)$, \eqref{a-4-035} is equivalent to 
\begin{equation}\label{a-4-039}\begin{cases}
D_{5n}(x')=r\partial_r\bpi_{3, n}^{1}(\Phi_3)+\partial_1\bpi_{3, n}^{1}(\Phi_2)-\partial_2\bpi_{3, n}^{1}(\Phi_1)\\[2mm]
~~~~~~~~~~~~~~~~-nx_2\bpi_{3, n}^{2}(\Phi_2)-nx_1\bpi_{3, n}^{2}(\Phi_1)=0,~~|x'|=\ell,\\[2mm]
D_{6n}(x')=r\partial_r\bpi_{3, n}^{2}(\Phi_3)+\partial_1\bpi_{3, n}^{2}(\Phi_2)-\partial_2\bpi_{3, n}^{2}(\Phi_1)\\[2mm]
~~~~~~~~~~~~~~~~+nx_2\bpi_{3, n}^{2}(\Phi_2)+nx_1\bpi_{3, n}^{2}(\Phi_1)=0,~~|x'|=\ell.
\end{cases}
\end{equation}

Also, similar to \eqref{a-4-018}, we denote
\begin{equation}\label{a-4-041}
D_{in}(x')=d_{in0}(r)+\sum\limits_{m=1}^{+\infty}(d_{inm}^{1}(r)\cos(m\theta)+d_{inm}^{2}(r)\sin(m\theta))~~(i=5, 6).
\end{equation}
As in Lemma \ref{lem-a-A1}, the determination of $d_{*}^{\dagger}$ in \eqref{a-4-041} is arranged in Lemma \ref{lem-a-A2}. From  \eqref{a-4-041}, Lemma \ref{lem-a-A2} and \eqref{a-4-019}-\eqref{a-4-029},  a direct but tedious verification shows that \eqref{a-4-039}, equivalently \eqref{a-4-035}, stands automatically. 

Now, according to \eqref{a-4-0440} and \eqref{a-4-005}, 
\begin{equation}\label{a-4-043}
\Psi_1=\boldsymbol{\xi}\cdot u=\boldsymbol{\xi}\cdot(\nabla\times\Phi)\in rL^{p}(\D),
\end{equation}
where, the class $rL^{p}(\D)=\{rf: f\in L^{p}(\D)\}$. Combining \eqref{a-4-043} with problem \eqref{a-4-004} and \eqref{a-4-035}  arrives at
\begin{equation}\label{a-4-045}\begin{cases}
    -\Delta\Psi_1=0,~~x\in\D,\\
    \Psi_1\in rL^{p}(\D),\\
    \Psi_1=0,~~x\in\partial\D.
\end{cases}
\end{equation}
Then, as in {\bf Step 1}, combining this with Remark \ref{lem-a3-21} yields that $\Psi_1=\boldsymbol{\xi}\cdot u=0$, \emph{i.e.}, the solution $u$ of the problem \eqref{a-4-003} given in \eqref{a-4-0440} is zero swirl.

{\bf Step 3. Helical property of $u$.}

The helical property of $u$ given in \eqref{a-4-0440} is just a routine, and the detailed verification is omitted here.

{\bf Step 4. Uniqueness of $u$.}

For the uniqueness of $u$, we just need to consider $\omega=0$ in the problem \eqref{a-4-003}. Then $u$ satisfies
\begin{equation}\label{a-4-046}\begin{cases}
\nabla\times u=0,~~\nabla\cdot u=0,~~x\in\D,\\
\boldsymbol{\xi}\cdot u=0,~~x\in\D,\\
x_1 u_1+x_2 u_2=0,~~x\in\partial\D,\\
u(x)=o(|x'|),~~\text{as}~~|x'|\to\infty.
\end{cases}
\end{equation}

By the analysis in Subsection \ref{a-V-0I}, 
\begin{equation}\label{a-4-050}
\bpi_0(u)=\gamma H(x),
\end{equation}
for any constant $\gamma$. In the re-normalized sense $\lim\limits_{|x'|\to\infty}\bpi_0(u)=o(1)$, $\gamma=0$.

We write 
\begin{equation}\label{a-4-051}\begin{aligned}
\bpi_3(u)&=u_r e_r+u_{\theta}e_{\theta}+u_3 e_3\\
&=u_r(\cos\theta, \sin\theta, 0)+u_{\theta}(-\sin\theta, \cos\theta, 0)+u_3(0, 0 , 1).
\end{aligned}
\end{equation}
Then, it derives from \eqref{a-4-046} and \eqref{a-4-051} that
\begin{equation}\label{a-4-052}\begin{cases}
    \Delta u_3=0,~x\in\D,\\
    \partial_3 u_r-\partial_r u_3=0,~u_{\theta}=0,~x\in\D,\\
    u_r=u_3=o(|x'|),~|x'|\to\infty,\\
    \partial_r u_3=0,~x\in\partial\D.
\end{cases}
\end{equation}
It derives from Theorem \ref{lem-a5-10} that problem \eqref{a-4-051} has a unique solution $u_3=\bpi_3(u_3)=0$ and then $\bpi_3(u)=0$ in \eqref{a-4-051}. Combing this with \eqref{a-4-050} yields uniqueness in the re-normalized sense in Theorem \ref{lem-a4-3} and we complete the proof of Theorem \ref{lem-a4-3}.
\end{proof}

\subsubsection{Proof of Theorem \ref{lem-a2-li-09}}

\begin{proof} Based on Theorem \ref{lem-a4-3}, we only need to establish the estimate \eqref{a-2-009} and \eqref{a-2-010} with $\gamma=0$. For the general $\gamma$, we easily recover the desired estimates similar to Theorem \ref{lem-a4-3}.

According to the proof of Theorem \ref{lem-a4-3} and \eqref{a-4-004-1}, the unique re-normalized solution $u$ of problem \eqref{a-1-005s}-\eqref{BC} with $u=o(|x'|)$ as $|x'|\to\infty$ ( \emph{i.e.}, the problem \eqref{a-4-003}) can be expressed as in \eqref{a-4-0440}. Therefore, the estimate \eqref{a-2-009} comes from \eqref{a-4-004-1},  Theorem \ref{lem-a3-1}, Theorem \ref{lem-a3-4} and \eqref{a-4-013}-\eqref{a-4-0440}. 

Next we will pay attention to the proof of estimate \eqref{a-2-010} with $\gamma=0$. The proof will be divided into three steps.

Step 1: we claim that 
\begin{equation}\label{b-01}
    \|u\|_{W^{1,4}(\D)}+\|u\|_{L^{\infty}(\D)}\leq C({\ell}) \|\omega\|_{L^p\cap L^1(\D)},\quad p\geq 4.
\end{equation}

Indeed, according to the interpolation theorem, we easily know $\|\omega\|_{L^4(\D)}\leq C({\ell}) \|\omega\|_{L^p\cap L^1(\D)}$. Moreover, with the help of \eqref{a-2-009} and \eqref{a-3-1141} in Lemma \ref{lem-a3-100}, \eqref{b-01} holds true.

Step 2: we assert that 
\begin{equation}\label{b-02}
    \|\nabla (\chi_1 u)\|_{L^p(\D)}\leq C({\ell})p\|\omega\|_{L^p\cap L^1(\D)},
\end{equation}
where  $\chi_1=\chi_1(r)$ and $\chi_2=\chi_2(x_3)$ (for later use) are smooth cutoff functions defined as
\begin{equation*}\begin{aligned}
    &0\leq \chi_1(r)\leq 1;~~\chi_1(r)=1,~r\leq 3\ell;~\chi_1(r)=0,~r\geq 4\ell,\\
    &0\leq \chi_2(x_3)\leq 1;~~\chi_2(x_3)=1,~~[-\pi, 3\pi];~~\chi_2(x_3)=0,~~\mathbb{R}\backslash [-2\pi, 4\pi].
\end{aligned}
\end{equation*}

Indeed, we define $Q=\{\ell<r<6\ell\}\times [-4\pi, 6\pi]$.  For $v=\chi u:=\chi_1\chi_2 u$, one has on $\D$
\[
\nabla\times v=\chi \omega+\nabla\chi \times u,
~~
\nabla\cdot v =\nabla\chi \cdot u,~~v\cdot \boldsymbol{n}\bigl|_{\partial\D}=0.
\]
By virtue of \eqref{b-01}, it yields that
$$\|\nabla \cdot v\|_{W^{1,4}(Q)}\leq C({\ell})\|\omega\|_{L^p\cap L^1(\D)}.$$

Then we construct the auxiliary function $\phi$ in $Q$, which satisfying that
\begin{equation*}\label{b-03}
\begin{cases}
    \Delta \phi=\nabla \cdot v,~~\text{in}~~Q,\\
\partial_{\boldsymbol{n}}\phi =0,~~\text{on}~~\partial Q,\\
\int_Q\phi=0.
\end{cases}
\end{equation*}
According to the elliptic theory, it holds that
\begin{equation}\label{b-04}
   \|\nabla^2 \phi\|_{W^{1,4}(Q)}\leq  C(\ell)\|\nabla\cdot v\|_{W^{1,4}(Q)}\leq C({\ell})\|u\|_{W^{1,4}(Q)}\leq C({\ell})\|\omega\|_{L^p\cap L^1(\D)}.
\end{equation}

Moreover, we define  $W:=v-\nabla \phi$, which satisfies
\begin{equation*}\label{b-05}
\begin{cases}
 {\rm div}~W=0,~~\text{in}~~Q,\\
{\rm curl}~ W=\chi \omega+\nabla\chi\times u,~~\text{in}~~Q,\\
W\cdot \boldsymbol{n}\mid_{\partial Q}=0,\\
\int_{\gamma_{j}}W\cdot ds=0,\ j=1,2,
\end{cases}
\end{equation*}
where the closed curves $\gamma_1$ is the azimuthal loop that winds once around the inner cylinder at fixed radius and axial coordinate, and $\gamma_2$ is the axial loop that traverses one axial period at fixed radius and azimuthal angle, respectively, which form the basis of one-dimensional singular homologies of the domain $Q$. Therefore, utilizing Lemma 4.1 of Yudovich \cite{VY-1}, we obtain
\begin{equation}\label{b-06}
\|\nabla W\|_{L^p(Q)}
\le C(\ell)\frac{p^2}{p-1}
\left(\|\chi \omega+\nabla\chi\times u\|_{L^p(Q)}\right).
\end{equation}
Recalling \eqref{b-01}, \eqref{b-04}--\eqref{b-06} and $p\geq 4$, we easily obtain that
\begin{equation*}\begin{aligned}
\|\nabla (\chi_1 u)\|_{L^p(\D)}\leq& \|\nabla W\|_{L^p(Q)}+C(\ell)\|\nabla^2\phi\|_{L^{\infty}(Q)}\\
\leq& \|\nabla W\|_{L^p(Q)}+C(\ell)\|\nabla^2\phi\|_{W^{1, 4}(Q)}\\
\leq& C({\ell}) p\|\omega\|_{L^p\cap L^1(\D)}.
\end{aligned}
\end{equation*}
This yields \eqref{b-02}.

Step 3: The estimate in far-fields is the following:
\begin{equation}\label{b-07}
    \|\nabla ((1-\chi_1) u)\|_{L^p(\D)}\leq C(\ell)p\|\omega\|_{L^p\cap L^1(\D)}.
\end{equation}

In fact, we define $V:=(1-\chi_1)\chi_2 u$. Then we extend $V$ to the whole space $\mathbb{R}^3$. With the help of the singular integration theory, it follows that
\begin{equation*}\label{b-08}
    \|\nabla V\|_{L^p(\mathbb{R}^3)}\leq Cp(\|{\rm div}V\|_{L^p(\mathbb{R}^3)}+\|{\rm curl} V\|_{L^p(\mathbb{R}^3)}).
\end{equation*}
Recalling that ${\rm div} V=\nabla ((1-\chi_1)\chi_2)\cdot u$ and ${\rm curl}V=(1-\chi_1)\chi_2\eta \omega+\nabla ((1-\chi_1)\chi_2)\times u,$ and keeping in mind that \eqref{b-01}, we derive \eqref{b-07} as in the same way to obtain \eqref{b-02}.

Finally, together with \eqref{b-02} and \eqref{b-07}, we obtain \eqref{a-2-010}, which completes the proof of  Theorem \ref{lem-a2-li-09}.
\end{proof}

\subsubsection{Higher order regularity}
	
For the purpose of the global existence, due to the regional coverage skill as in Remark 3.2 of \cite{JLN} and the estimate of div-curl system in  Lemma 2.5 of \cite{BB}, we can establish the following estimates of higher order regularity:
\begin{cor}\label{lem-a5-1} {\it Under the notations and assumptions in Theorem \ref{lem-a4-100} and Theorem \ref{lem-a4-3}, when $\omega=\boldsymbol{\xi}\omega_3$ for any helical function $w_3\in W^{k, p}\cap L^1(\D)$ for $k\in\mathbb{N}$, then the unique solution $u$ of problem \eqref{a-4-003} obtained in Theorem \ref{lem-a4-3} satisfies for any $1\leq \alpha <2$ and $p\alpha>2$,
\begin{equation}\label{a-4-047}
\|r^{-\alpha}u\|_{W^{k+1, p}(\D)}\leq C(k, p, \ell)\|\omega_3\|_{W^{k, p}\cap L^1(\D)}.
\end{equation}

Furthermore, when $\boldsymbol{\xi}\omega_3\in W^{k, p}\cap L^1(\D)$ for $k\in \mathbb{N}$ and $p\geq 4$, one has
\begin{equation}\label{a-4-0471}
\|u\|_{W^{k+1, p}(\D)}\leq C(k, p, \ell)\|\boldsymbol{\xi}\omega_3\|_{W^{k, p}\cap L^1(\D)}.
\end{equation}}
\end{cor}

\begin{proof} Choose a smooth function $\chi(x)\in C_0^{\infty}(B_{8\ell}(0)\times [-3\pi, 3\pi])$ that satisfies $0\leq \chi(x)\leq 1$ and $\chi(x)=1$ when $x\in B_{6\ell}(0)\times[-2\pi, 2\pi]$. In addition, set $v=\chi(x)u$. Then it derives from problem \eqref{a-4-003} that
\begin{equation}\label{a-4-048}\begin{cases}
\nabla\times v=\chi(x)\boldsymbol{\xi}\omega_3+\nabla\chi\times u,~~x\in (B_{8\ell}\cap \O_{\ell})\times [-3\pi, 3\pi],\\
\nabla\cdot v=\nabla\chi\cdot u,~~x\in (B_{8\ell}\cap \O_{\ell})\times [-3\pi, 3\pi],\\
x_1 v_1+x_2 v_2=0, ~~x\in\partial\O_{\ell}\times [-3\pi, 3\pi],\\
v~~\text{compactly supported in}~~B_{8\ell}(0)\times [-3\pi, 3\pi].
\end{cases}
\end{equation}
Using Lemma 2.5 in \cite{BB}, it yields from problem \eqref{a-4-048} and the estimate \eqref{a-4-033b} that
\begin{equation}\label{a-4-049}\begin{aligned}
\|r^{-\alpha}u\|_{W^{k+1, p}((B_{4\ell}(0)\cap \O_{\ell})\times\mathbb{T})}\leq& C(k, p, \ell)(\|\omega_3\|_{W^{k, p}(\D)}+\|u\|_{L^p(B_{8\ell}\cap \O_{\ell})\times\mathbb{T})})\\
\leq& C(k, p, \ell)\|\omega_3\|_{W^{k, p}(\D)}.
\end{aligned}
\end{equation}

Furthermore, since $-\Delta u=\nabla\times (\boldsymbol{\xi}\omega)$ derived from problem \eqref{a-4-003}, then for any $m=(m_1, m_2)\in\mathbb{N}^2$ with $|m|\geq 4$, by the elliptic interior estimate (Theorem 9.11 of \cite{GT}), one has
\begin{equation*}
\|u\|_{W^{k+1, p}(B_{2\ell}(m\ell)\times\mathbb{T})}^p\leq C(k, p, \ell)(\|\boldsymbol{\xi}\omega_3\|_{W^{k+1, p}(B_{3\ell}(m\ell)\times\mathbb{T})}^p+\|u\|_{L^p(B_{2\ell}(m\ell)\times\mathbb{T})}^p).
\end{equation*}
This implies
\begin{equation*}\begin{aligned}
&\|(|m|\ell)^{-\alpha}u\|_{W^{k+1, p}(B_{2\ell}(m\ell)\times\mathbb{T})}^p\\
\leq& C(k, p, \ell)(\|(|m|\ell)^{-\alpha}\boldsymbol{\xi}\omega_3\|_{W^{k+1, p}(B_{3\ell}(m\ell)\times\mathbb{T})}^p+\|(|m|\ell)^{-\alpha}u\|_{L^p(B_{2\ell}(m\ell)\times\mathbb{T})}^p).
\end{aligned}
\end{equation*}
Combining this with \eqref{a-4-049} and the regional coverage skill as in Remark 3.2 of \cite{JLN} shows \eqref{a-4-047}. 

In the same way, the estimate \eqref{a-4-0471} comes from problem \eqref{a-4-003}, Lemma 2.5 of \cite{BB} and \eqref{a-2-009} with $p^*=p$ directly. Finally, we complete the proof of Corollary \ref{lem-a5-1}.
\end{proof}

\section{Proof of global existence with finite \texorpdfstring{$p$}{p}: Theorem \ref{lem-a2-06}}\label{a-vi}

This section is devoted to proving Theorem \ref{lem-a2-06}. In fact, we mainly pay attention to  the existence of  solution $u$  to problem \eqref{eu} satisfying estimates \eqref{d-011} and \eqref{d-021} with the initial data  $u_0=\Bs[\omega_{0,3}]$ for the special case that $\gamma_0=0$.
Once it succeeds, we recover them to the general constant $\gamma_0.$ 

We state the step for the general constant $\gamma_0$ in the first subsection. Later, the proof of Theorem \ref{lem-a2-06} with $\gamma_0=0$ is designed in two steps: constructing an approximate smooth helical solution consequence without helical swirl and the converging argument in the sense of weak solution defined in Definition \ref{lem-a2-05}. 

\subsection{The case of the general parameter \texorpdfstring{$\gamma_0$}{gamma0}}
We state it as the following Proposition:

\begin{prop}\label{prop6}
If the results of Theorem \ref{lem-a2-06} is valid for $\gamma_0=0$, then it holds true for the general $\gamma_0.$ In other words, if $u_0=\Bs[\omega_{0,3}]+\gamma_0 H(x)$  and
there 
 exists  $u=\Bs[\omega_3]+\gamma(t) H(x)$ to problem \eqref{eu} satisfying estimates \eqref{d-011} and \eqref{d-021} with  $\gamma_0$ replaced by $\|\gamma(t)\|_{L^{\infty}([0, T])}$, then $\gamma(t)=\gamma_0,~a.e. ~t$.
\end{prop}


\begin{proof} We just need to show that, if problem \eqref{eu} has a weak solution
\begin{equation}\label{d-01}
    u=\Bs[\omega_3]+\gamma(t) H(x),
\end{equation}
in the sense of Definition \ref{lem-a2-05} with $u_0=\Bs[\omega_{0,3}]+\gamma_0 H(x)$, then $\gamma(t)=\gamma_0,~a.e.~ t$.

Define a smooth and non-negative cut-off $\zeta(r)$ compactly supported in $(1,2)$. For $R>\ell,$ we assume
$\rho_R(x)=cR^{-2}\zeta(r/R)$ with $\int_{\D}\rho_R(x)dx=1.$ Notice that $\rho_R(x)$ is independent of the variable $x_3$ and 
\begin{equation}\label{d-04}
    \|\rho_R(x)\|_{L^{\infty}(\D)}\leq C R^{-2},~~\|\rho_R'(x)\|_{L^{\infty}(\D)}\leq CR^{-3}.
\end{equation}
 Also define a smooth function $\psi(t)$ with compact support in $[0,T)$ for any $T>0.$ 

Now applying the test function $\Phi=\psi(t)\rho_R(x)e_3$ to \eqref{a-2-007} in Definition \ref{lem-a2-05}, we have
\begin{equation}\label{d-02}
    \int_0^T \psi'(t)dt \int_{\D} u_3\rho_R(x)dx+\int_{\D}u_{0,3}\psi(0)\rho_R(x)dx+\int_0^T \psi(t)dt\int_{\D} u_3 (u\cdot\nabla)\rho_R(x)dx=0.
\end{equation}
Let $m_R(t)=\int_{\D} u_3(t,x)\rho_R(x)dx.$ Then according to the expression of $u$ in \eqref{d-01}, recalling the facts that $u_3(x)=\pi_0(u_3)(r)+\pi_3(u_3)(x',x_3)$ in Section \ref{a-v}, it yields 
\begin{equation}\label{d-03}
    m_R(t)=-\gamma(t)+\int_{\D}\pi_0(u_3)(x)\rho_R(x)dx,
\end{equation}
since $\rho_R(x)$ is independent of the variable $x_3$ and $\int_0^{2\pi} \pi_3(u_3)dx_3=0$.

Recalling from \eqref{a-4-003-02}, $\omega_3\in L^p\cap L^1(\D)$ and \eqref{d-04},
we easily know that
$$
|\int_{\D} \pi_0(u_3)\rho_R(x)dx|\leq \frac{1}{4\pi^2}\|\omega_3\|_{L^{\infty}([0, T]; L^1(\O_R\times\mathbb{T}))}\rightarrow 0~(R\to +\infty).
$$
Then, it follows from \eqref{d-03} that
\begin{equation}\label{d-06}
    m_R(t)\rightarrow -\gamma(t) ~\hbox{\ in\ } L^1(0,T).
\end{equation}
Similarly, 
\begin{equation}\label{d-07}
    m_{0,R}:=\int_{\D} u_{0,3}(x)\rho_R(x)dx \rightarrow -\gamma_0 ~\hbox{\ in\ } L^1(0,T).
\end{equation}

Define $J_R:=\int_{\D} u_3 (u\cdot\nabla)\rho_R(x)dx.$ With the help of the property of $\rho_R(x)$, we know that
\begin{equation}\begin{aligned}\label{d-08}
    J_R=& \int_{\D} \Bs[\omega_3]_{, 3} (u\cdot\nabla) \rho_R(x) dx-\gamma(t)\int_{\D} (u\cdot\nabla) \rho_R(x)dx\\
    :=&J_R^1+J_R^2.
\end{aligned}
\end{equation}
Obviously,
$$
J_R^2=\int_{\D} (u\cdot \nabla) \rho_R(x) dx=0,
$$
because of the divergence free of $u.$ Moreover, 
$$
J_R^1=\int_{\D} \Bs[\omega_3]_{, 3} (\Bs[\omega_3]\cdot \nabla)\rho_R(x)dx
=\int_{\D} \Bs[\omega_3]_{, 3} (\Bs[\omega_3]\cdot e_r)\rho_R'(x)dx.
$$
Using estimates \eqref{a-2-009} with $\gamma=0$, we know that
for some fixed $q\in (1, \min\{p, \frac 43\}),$ 
\begin{equation*}
    \|r^{-1} \Bs[\omega_3]\|_{L^{q^*}}\leq \|\omega_3\|_{L^q}\leq C\|\omega_3\|_{L^1\cap L^p(\D)},
\end{equation*}
where $q^*=\frac{2q}{2-q}\in (2,4).$ 
Then, by virtue of \eqref{d-04}
\begin{equation*}\begin{aligned}
   |J_R^1|&\leq R^{-3}\int_{A_R\times \mathbb{T}} |\Bs[\omega_3]|^2 dx\\
    &\leq C R^{-1}\int_{A_R\times \mathbb{T}} |r^{-1}\Bs[\omega_3]|^2dx\\
&\leq C R^{-1}\mu{(A_R)}^{1-\frac {2} {q^*}}\|r^{-1}\Bs[\omega_3]\|_{L^{q^*}}^2\\
&\leq CR^{1-\frac{4}{q^*}}\|\omega_{0,3}\|_{L^p\cap L^1(\D)}\to 0~(R\to +\infty),
\end{aligned}
\end{equation*}
since $A_R=\{(r,\theta):R<r<2R, \theta\in (0,2\pi)\}$ and the Lebesgue measure $|A_R|=3\pi^2 R^2$. Therefore, we easily know that 
\begin{equation}\label{d-05}
J_R\rightarrow 0~(R\to +\infty).
\end{equation}

Taking \eqref{d-06}-\eqref{d-07} and \eqref{d-05} back to \eqref{d-02}, it follows that
\begin{equation*}
    \int_0^T \psi'(t)\gamma(t)dt+\gamma_0 \psi(0)=0, 
\end{equation*}
which implies that$$\gamma(t)\equiv \gamma_0~~a.e.~t$$

Finally, after the direct computation on the expression of $u$ in \eqref{d-01} with $\gamma(t)=\gamma_0$, we easily derive the estimates \eqref{d-011} and \eqref{d-021} for the nonzero constant $\gamma_0.$ Then we complete the proof of Propostion \ref{prop6}.
\end{proof}

\subsection{Approximate solutions}

For the aim of constructing the approximate smooth helical solution consequence, we first smooth the initial data in the following manner:

\begin{lem}\label{lem-a6-01}  {\it For any helical function $\omega_0\in L^p\cap L^1(\D)$, there exists an approximate smooth consequence $\omega_0^{k}\in C_0^{\infty}((B_{2k}(0)\backslash B_{\ell}(0))\times\mathbb{T})~(k\in\mathbb{N}, k\geq \ell+1)$ with helical symmetry, such that
\begin{equation}\label{a-6-001}
\lim\limits_{k\to +\infty}\|\omega_0^{k}-\omega_0\|_{L^p\cap L^1(\D)}=0.
\end{equation}
}
\end{lem}

\begin{proof}
For any positive integer $k\geq\ell+1$ and $\boldsymbol{1}_{B_k(0)}$ being the characteristic function on $B_k(0)$, we define 
\begin{equation*}
\omega_{0, k}(x)=\begin{cases}
\omega_0(x)\boldsymbol{1}_{B_k(0)},~~x\in\D,\\
0,~~x\in B_{\ell}(0)\times\mathbb{T}.
\end{cases}
\end{equation*}

Let  $\rho_1(|x'|)\in C_0^\infty({\mathbb{R}}^2), \rho_2(x_3)\in C^{\infty}(\mathbb{T})$ with $\int_{{\mathbb{R}^2}}\rho_1(|x'|)dx'=1$ and $\int_{-\pi}^{\pi}\rho_2(x_3)dx_3=1$. 
Then for any positive integer $k$, 
\begin{equation*}
\omega_0^{k}(x)=k^{3}\int_{-\pi}^{\pi}\int_{\mathbb{R}^2}\rho_1(k |x'-y'|)\rho_2(k (x_3-y_3))\omega_{0, k}(y)dy.
\end{equation*}
The properties of periodicity in $x_3$-direction and the helical symmetry of $\omega_0^{k}(x)$ can be verified directly. The estimate \eqref{a-6-001} is also a standard result in $L^p\cap L^1(\D)$ and we complete the proof of Lemma \ref{lem-a6-01}.
\end{proof}

The approximate smooth helical solution sequence $\{u^k\}_{k\in\mathbb{N}, k\geq l+1}$  of the problem \eqref{a-1-001} with \eqref{BC} is determined via the following problems
\begin{equation}\label{a-6-002}\begin{cases}
u^k=\Bs[\omega^k],~~t>0, x\in\D,\\
\partial_t \omega_3^k+u^k\cdot\nabla \omega_3^k=0,~~t>0, x\in\D,\\
\omega_3^k(0, x)=\omega_0^k(x),~~x\in\D,
\end{cases}
\end{equation}
with the Biot-Savart operator $\Bs$ defined in Theorem \ref{lem-a4-3}.

For the readers' convenience, to consider the global well-posedness of the problem \eqref{a-6-002} with smooth initial data, we should establish a kind of \textbf{log}-type estimates via the argument of the famous Beal-Kato-Majda criterion as in \cite{BKM}. To this end, we first consider the problem \eqref{a-3-040}:
\begin{lem}\label{lem-a-B1} {\it For any $T>0$ and $4<\beta<+\infty$, when $f(t, x)\in L^{\infty}([0, T]; W^{1, \beta}\cap L^{\infty}\cap L^1(\D))$ and supported in $\textbf{Q}_{T}:=\{(t, x): \ell\leq |x'|\leq m_0 e^{t}, 0\leq t\leq T\}$ for some $m_0>0$, then the solution $\varphi=\textbf{L}(x_j f)$ of the problem \eqref{a-3-040} obtained in Theorem \ref{lem-a3-4}
satisfies for any $\rho\in (0, 1)$ that
\begin{equation}\label{a-B-001}\begin{aligned}
&\|\nabla^2\varphi(t)\|_{L^{\infty}(\textbf{Q}_{T})}\\
\leq& C(m_0)\left(\rho^{1-\frac{3}{\beta}}\|\nabla(x_j f)\|_{L^{\beta}}+(1-\log\rho)\|x_j f\|_{L^{\infty}}+\|x_j f\|_{L^{\beta}}+e^{8t}\|\frac{\nabla\varphi}{|x'|^2}\|_{W^{1, \beta}}\right).
\end{aligned}
\end{equation}
}
\end{lem}

\begin{proof} We first consider the estimate \eqref{a-B-001} away from the boundary $\partial\D$. In this case, choose 
\begin{equation*}
\chi_0(r)\in C_0^{\infty}([0, 2\ell])\textrm{~with~} 0\leq \chi_0(r)\leq 1 \textrm{~and~} \chi_0(r)=1 (r\in  [0, \ell]).
\end{equation*}
Define $\chi_k(r)=\chi_0(2^{-k-1}r)-\chi_0(2^{-k}r)$ and one has
\begin{equation*}
\sum\limits_{k=0}^{+\infty}\chi_k(r)=1,~~r\in [0, +\infty).
\end{equation*}
Set $\chi_{-1}(x_3)\in C_0^{\infty}([-2\pi, 2\pi]), \chi_{-1}(x_3)=1$ when $|x_3|\leq \pi$. In addition, set $h_k(x)=\chi_k(|x'|)\chi_{-1}(x_3)$. Then, it derives from the problem \eqref{a-3-040} that for $k\geq 1$, $\varphi_k(x):=h_k(x)\varphi$ satisfies
\begin{equation}\label{a-B-002}
-\Delta\varphi_k=h_k(x)x_j f-(\Delta h_k \varphi+2\nabla h_k\cdot\nabla\varphi):=H_k^1(x)+H_k^2(x),~~\text{in}~~ \mathbb{R}^3.
\end{equation}
Following the process of verifying the formula (15) in \cite{BKM}, we obtain from \eqref{a-B-002} that for any $0<\rho<1$
\begin{equation}\label{a-B-003}\begin{aligned}
\|\nabla^2\varphi_k\|_{L^{\infty}}\leq &C\left(\rho^{1-\frac{3}{\beta}}\|\nabla H_k^1\|_{L^{\beta}}+(1-\log\rho)\|H_k^1\|_{L^{\infty}}+\|H_k^1\|_{L^{\beta}}+\|H_k^2\|_{W^{1, \beta}}\right)\\
\leq & C\left(\rho^{1-\frac{3}{\beta}}\|\nabla(x_j f)\|_{L^{\beta}}+(1-\log\rho)\|x_j f\|_{L^{\infty}}+\|x_j f\|_{L^{\beta}}+16^k\|\frac{\nabla\varphi}{|x'|^2}\|_{W^{1, \beta}}\right).
\end{aligned}
\end{equation}
Here, the last inequality comes from \eqref{a-B-002}, the homogeneous Dirichlet boundary of $\varphi$ on $\partial\D$ and the definition of $h_k(x)$.

For the case near the boundary $\partial\D$, we just need to follow the technology of flattening boundary as in Theorem 9.13 and Theorem 9.15 of \cite{GT} and the proof process obtaining \eqref{a-B-003}. Since the argument is standard, we omit the details. Finally, the estimate \eqref{a-B-001} comes from \eqref{a-B-003}, the estimate near the boundary $\partial\D$ and the definitions of $h_k$ and $\textbf{Q}_{T}$.\end{proof}

With the argument to establish \eqref{a-4-013}, we obtain from Lemma \ref{lem-a-B1} that when $\omega_3^k$ is supported in $\textbf{Q}_{T}$, then $\boldsymbol{L}[\boldsymbol{\xi}\omega_3^k]$ as well as $\Phi=\boldsymbol{L}[\omega]+\hat\Phi$ in problem \eqref{a-4-004} satisfy
\begin{equation}\label{a-B-004}\begin{aligned}
&\|\nabla^2\boldsymbol{L}[\boldsymbol{\xi}\omega_3^k](t)\|_{L^{\infty}(\textbf{Q}_{T})}+\|\nabla^2\hat\Phi\|_{L^{\infty}(\textbf{Q}_{T})}\\
\leq& C(m_0)\left(\rho^{1-\frac{3}{\beta}}\|\nabla(\boldsymbol{\xi}\omega_3^k)\|_{L^{\beta}}+(1-\log\rho)\|\boldsymbol{\xi}\omega_3^k\|_{L^{\infty}}+\|\boldsymbol{\xi}\omega_3^k\|_{L^{\beta}}+e^{8t}\|\frac{\nabla\boldsymbol{L}[\boldsymbol{\xi}\omega_3^k]}{|x'|^2}\|_{W^{1, \beta}}\right)\\
\leq &C(m_0)\left(\rho^{1-\frac{3}{\beta}}\|\nabla(\boldsymbol{\xi}\omega_3^k)\|_{L^{\beta}}+(1-\log\rho)\|\boldsymbol{\xi}\omega_3^k\|_{L^{\infty}}+\|\boldsymbol{\xi}\omega_3^k\|_{L^{\beta}}+e^{8t}\|\omega_3^k\|_{L^1\cap L^{\infty}}\right),
\end{aligned}
\end{equation}
where the last estimate comes from \eqref{a-4-013} and \eqref{a-4-047} in Corollary \ref{lem-a5-1} with $\alpha=2$.

Based on the estimate \eqref{a-B-004}, the global well-posedness of the problem \eqref{a-6-002} can be stated as:

\begin{thm}\label{lem-a6-02} {\it For each smooth helical symmetric function $\omega_0^k$ defined in Lemma \ref{lem-a6-01}, the problem \eqref{a-6-002} has a unique normalized global smooth helical solution $(u^k, \omega_3^k)$  satisfying for $1\leq \alpha<2$ and $p\alpha>2$,
\begin{equation}\label{a-6-0021}
\|r^{-\alpha}u^k(t)\|_{W^{1, p}(\D)}\leq C(p, \ell)\|\omega_0^k\|_{L^p\cap L^1(\D)}~~(t\geq 0).
\end{equation}

}
\end{thm}

\begin{proof} First, we claim the local existence, \emph{i.e.}, for each $k\in\mathbb{N}\cap [\ell+1, +\infty)$, there exists a constant $T^k>0$ such that the problem \eqref{a-6-002} has a unique smooth helical solution 
\begin{equation}\label{a-6-003}\begin{cases}
u^k\in \bigcap\limits_{i=0}^{1}C^{i}([0, T^k]; W^{2-i, \beta}(\D)),\\[2mm] 
\boldsymbol{\xi}\omega_3^k\in \bigcap\limits_{i=0}^{1}C^{i}([0, T^k]; W^{1-i, \beta}(\D)).
\end{cases}
\end{equation}
for any $4<\beta<+\infty$.

Actually, due to the Sobolev embedding theorem, when assuming $\sup\limits_{t\in [0, T^k]}\|u^k(t)\|_{W^{2, \beta}}\leq M_k$ for $\beta>4$ fixed, one has $\sup\limits_{t\in [0, T^k]}\|u^k(t)\|_{W^{1, \infty}}\leq CM_k$ for some generic positive constant $C$. Consequently, it derives from the problem \eqref{a-6-002} and the definition of $\omega_0^k$ in Lemma \ref{lem-a6-01} that $\omega_3^k$ is compactly supported in $\{(t, x): 0\leq t\leq T^k, \ell\leq |x'|\leq 2k+CM_k t\}$. In addition, it derives from \eqref{a-6-002} that
\begin{equation*}
\sup\limits_{t\in [0, T^k]}\|\left<x'\right>\omega_3^k(t)\|_{W^{1, \beta}\cap L^1(\D)}\leq C\|\langle x'\rangle\omega_0^k\|_{W^{1, \beta}\cap L^1(\D)} e^{C (1+M_k) T^k},
\end{equation*}
with $\left<x'\right>=\sqrt{1+|x'|^2}$. Combining this with \eqref{a-4-0471} shows
\begin{equation*}
\sup\limits_{t\in [0, T^k]}\|u^k(t)\|_{W^{2, \beta}}\leq C(\beta)\|\left<x'\right>\omega_0^k\|_{W^{1, \beta}\cap L^1(\D)}e^{C (1+M_k) T^k}.
\end{equation*}
So we choose $M_k=C(\beta)e\|\left<x'\right>\omega_0^k\|_{W^{1, \beta}\cap L^1(\D)}$ and $C (1+M_k) T^k\leq \frac{1}{2}$ to close the assumption. The closure for the local unique existence of the problem \eqref{a-6-002} is a routine verification via tracking the proof process of Theorem 3.4 in \cite{AA} and Theorem 3.11 in \cite{BLN}.

Similar to the remarkable argument in \cite{BKM}, the global well-posedness of the problem \eqref{a-6-002} is  verified in the following way. Based on the local well-posedness, assume $T_{*}^{k}$ is the first finite time such that \eqref{a-6-003} fails with $T^k$ replaced by $T_{*}^k$, then 
\begin{equation}\label{a-6-0031}
\lim\limits_{t\nearrow T_*^k}\|u^k(t)\|_{W^{2, \beta}}=+\infty.
\end{equation}

For any $0<t<T_{*}^{k}$, it derives from the problem \eqref{a-6-002} that for any $4<\beta<+\infty$
\begin{equation}\label{a-6-0041}
\|\omega_3^k(t)\|_{L^{\beta}\cap L^1(\D)}=\|\omega_0^k\|_{L^{\beta}\cap L^1(\D)}.
\end{equation}
Combining this with \eqref{a-4-047} and Sobolev embedding theorem yields 
\begin{equation*}
\|r^{-1}u^k(t)\|_{L^{\infty}(\D)}\leq \|r^{-1}u^k(t)\|_{W^{1, \beta}(\D)}\leq C(\beta, \ell)\|\omega_0^k\|_{L^{\beta}\cap L^1(\D)}~(0\leq t<T_*^k)
\end{equation*}
due to the transport equation \eqref{a-6-002}$_2$ for $\omega_3^k(0, x)=\omega_{0, 3}^k$ and the compact support of $\omega_0^k$. Then it is not difficulty to know $w_3^k(t)$ is compactly supported in $\textbf{Q}_{T_*^k}$ with 
\begin{equation*}
m_0=(1+2k)C(\beta, \ell)\|\omega_0^k\|_{L^{\beta}\cap L^1(\D)}.
\end{equation*}
Combining this with \eqref{a-6-0041} arrives at
\begin{equation}\label{a-6-004}
\|\langle x'\rangle\omega_3^k(t)\|_{L^\beta\cap L^1}\leq (1+m_0)e^{T_*^k}\|\omega_0^k\|_{L^{\beta}\cap L^1(\D)}:=M_0<+\infty.
\end{equation}

Then it derives from \eqref{a-6-004}, the problem \eqref{a-6-002} , \eqref{a-4-0471} in Corollary \ref{lem-a5-1} and Sobolev embedding theorem that for $0\leq t<T_{*}^{k}$
\begin{equation}\label{a-6-005}
\|u^k(t)\|_{L^{\infty}}\leq C\|u^k(t)\|_{W^{1, \beta}}\leq C\|\left<x'\right>w_3^k(t)\|_{L^{\beta}\cap L^1}\leq C(1+m_0 e^t)\|w_0^k\|_{L^{\beta}\cap L^1}.
\end{equation}

In addition, when $\omega$ is replaced by $\boldsymbol{\xi}\omega_3^k$ in the problem \eqref{a-4-004}, by \eqref{a-4-004-1}, we write the solution as
\begin{equation*}
\Phi^k=\boldsymbol{L}[\boldsymbol{\xi}\omega_3^k]+\hat\Phi^k.
\end{equation*}
This, together with $u^k=\nabla\times \Phi^k+\frac{1}{4\pi^2}H(x)\iiint_{\O_r\times\mathbb{T}}\omega_3^k dx$ defined in \eqref{a-4-0440} and \eqref{a-B-004}, yields for any $\rho\in (0, 1)$  and any $T\in (0, T_*^k)$ that
\begin{equation}\label{a-6-006}\begin{aligned}
&\|\nabla u^k(t)\|_{L^{\infty}(\textbf{Q}_{T})}\\
\leq& C(m_0)\bigl(\rho^{1-\frac{3}{\beta}}\|\nabla(\left<x'\right>\omega_3^k)\|_{L^{\beta}}+(1-\log\rho)\|\left<x'\right>\omega_3^k\|_{L^{\infty}}\\
&+\|\left<x'\right>\omega_3^k\|_{L^{\beta}}+e^{8t}\|\omega_3^k\|_{L^1\cap L^{\infty}}\bigr).
\end{aligned}
\end{equation}


By the standard energy estimates with  the problem \eqref{a-6-002}, one has for $0<t\leq T<T_*^k$ that
\begin{equation*}\begin{cases}
\frac{d}{dt}\|\left<x'\right>w_3^k(t)\|_{L^{\infty}\cap L^1}\leq C(\beta)\|u^k(t)\|_{L^{\infty}}\|\left<x'\right>w_3^k(t)\|_{L^{\infty}\cap L^1},\\[2mm]
\frac{d}{dt}\|\left<x'\right>w_3^k(t)\|_{W^{1, \beta}}\leq  C(\beta)\|u^k(t)\|_{W^{1, \infty}(\textbf{Q}_T)}\|\left<x'\right>w_3^k(t)\|_{W^{1, \beta}}.
\end{cases}
\end{equation*}
Combining this with \eqref{a-4-0471} in Corollary \ref{lem-a5-1} and \eqref{a-6-006} arrives at for $0<t<T_{*}^k$
\begin{equation}\label{a-6-007}\begin{aligned}
\|\left<x'\right>w_3^k(t)\|_{L^{\infty}\cap L^1}&\leq \|\left<x'\right>w_0^k\|_{L^{\infty}\cap L^1}e^{\{C(\beta)\int_0^t \|u^k(s)\|_{L^{\infty}}ds\}}\\
&\leq \|\left<x'\right>w_0^k\|_{L^{\infty}\cap L^1}e^{\{C(\beta, \ell)M_0\}},
\end{aligned}
\end{equation}
and
\begin{equation}\label{a-6-008}\begin{aligned}
\|\left<x'\right>w_3^k(t)\|_{W^{1, \beta}}&\leq \|\left<x'\right>w_0^k(t)\|_{W^{1, \beta}}e^{\{C(\beta)\int_0^t\|u^k(s)\|_{W^{1, \infty}(\textbf{Q}_T)}ds\}}\\[2mm]
&\leq C_* e^{\left(\int_0^{t}\left(\rho^{1-\frac{3}{\beta}}\|\left<x'\right>\omega_3^k(s)\|_{W^{1, \beta}}+(1-\log\rho)\|\left<x'\right>\omega_3^k(s)\|_{L^{\infty}}\right)ds\right)}
\end{aligned}
\end{equation}
with $C_*=C(m_0, M_0, e^{8T_*^k}\|\omega_0^k\|_{L^{\beta}\cap L^1}, \|\left<x'\right>w_0^k(t)\|_{W^{1, \beta}})$ and any $\rho\in (0, 1)$.

Then similar to the argument in \cite{BKM}, choosing $\rho^{1-\frac{3}{\beta}}=\frac{1}{1+\|\left<x'\right>w_3^k(t)\|_{W^{1, \beta}}}$ in \eqref{a-6-008} arrives at
\begin{equation*}
\|\left<x'\right>w_3^k(t)\|_{W^{1, \beta}}\leq C(1+C_*).
\end{equation*}
Combining this with \eqref{a-4-0471} shows for any $0\leq T<T_*^k$ that
\begin{equation*}
\lim\limits_{t\nearrow T_*^k}\|u^k(t)\|_{W^{2, \beta}}\leq \sup\limits_{t\in [0, T_*^k)}\|u^k(t)\|_{W^{2, \beta}}\leq C(\beta)(1+C_{*})<+\infty.
\end{equation*}
This contradicts \eqref{a-6-0031} and, therefore, $T_*^k=+\infty$.  Finally, we establish the global well-posedness of the problem \eqref{a-6-002} and the estimate \eqref{a-6-0021}  is ensured by Corollary \ref{lem-a5-1}.
\end{proof}

\subsection{Global existence of weak solution}
Based on the Biot-Savart law established in Theorem \ref{lem-a4-3}-Theorem \ref{lem-a2-li-09} and the global well-posedness of the approximate problem \eqref{a-6-002}, we can prove our main result.

It derives from the approximate problem \eqref{a-6-002} that for each $k\in\mathbb{N}\cap [\lceil \ell\rceil+1, +\infty)$, $(u^k, P^k)$ is a classical solution of the problem \eqref{a-1-001} with \eqref{BC} when $u_0(x)$ is replaced by $u_0^k=\Bs[\omega_{0}^k]$, \emph{i.e,}, 
\begin{equation}\label{a-6-016}\begin{cases}
    \partial_t u^k+(u^k\cdot\nabla)u^k+\nabla P^k=0,\\
    \nabla\cdot u^k=0,\\
    u^k\cdot\boldsymbol{n}\bigl|_{\partial\D}=0,\\
    u^k(0, x)=\Bs[\omega_{0}^k]
\end{cases}
\end{equation}
in the space-time domain $[0, +\infty)\times\D$. Additionally, from \eqref{a-6-016}, $P^k$ is decided by
\begin{equation}\label{a-6-017}\begin{cases}
-\Delta P^k=\nabla\cdot((u^k\cdot\nabla)u^k),~~x\in\D,\\
P^k=O(1),~~\text{as}~~|x'|\to+\infty,\\
\nabla P^k\cdot\boldsymbol{n}\bigl|_{\partial\D}=-\frac{1}{\ell}((u_1^k)^2+(u_2^k)^2).
\end{cases}
\end{equation}

Therefore, for any $T>0$ and $\Phi(t, x)\in C_0^{\infty}([0, T); C_0^{\infty}(\overline{\D}))$ with $\nabla\cdot\Phi=0$ and $\Phi\cdot\boldsymbol{n}\bigl|_{\partial\D}=0$, it yields from \eqref{a-6-016} that
\begin{equation}\label{a-6-020}
\int_0^{T}\int_{\D}(u^k\cdot\Phi_t+u^k\otimes u^k:\nabla\Phi)dxdt=-\int_{\D}u_0^k(x)\cdot\Phi(0, x)dx.
\end{equation}

It is well-known that the problems \eqref{a-6-016} and \eqref{a-6-017} are associated with the Leray-Helmholtz decomposition. It is remarkable to emphasize that the property of the  Leray-Helmholtz decomposition in the exterior cylinder domain $\mathcal{D}$ is different from that of the full space in \cite{JLN}. Specifically, due to the appearance of the boundary, it is not obvious to recover the pressure from the velocity fields directly from \eqref{a-6-017} in the low-regularity setting. Recently, Bardos-Boutros-Titi \cite{BBT} constructed a counterexample to illustrate the boundary condition of the pressure in \eqref{a-6-017} to break down when the velocity field belongs to the H\"{o}der space $C^{0,\alpha}, \alpha<\frac12.$ In our case, we adapt the so-called '' the transposition method", which is originally developed by Lions–Magenes \cite{LM} for the elliptic-Neumann problem. The core principle is to solve a sufficiently regular adjoint boundary problem and move derivatives from the rough datum onto that adjoint solution, i.e., the pressure $P^k$ can be recovered from the following identity:
\begin{equation}\label{a-6-019}
    -\int_{\mathcal{D}} P^k\cdot \Delta \phi dx=\int_{\mathcal{D}} u^k\otimes u^k:D^2\phi dx,
\end{equation}
with $\phi \in C_0^{\infty}(\overline{\D})$ satisfying $\partial_{\boldsymbol{n}} \phi\bigl|_{\partial\D}=0$ once we established the velocity fields $u^k.$


Due to the preparations \eqref{a-6-016}-\eqref{a-6-019}, we start to prove the main result:

\begin{proof} [{\bf Proof of Theorem \ref{lem-a2-06}}] Based on the Biot-Savart law established in Theorem \ref{lem-a4-3}, the proof is combined with two parts: In \textbf{Part I}, we settle down the well-posedness of the problem \eqref{a-6-017} and $k$-independent estimates of $P^k$ to obtain the uniform bound when $\omega_0\in L^p\cap L^1(\D)$; In \textbf{Part II}, we pass limit in \eqref{a-6-020} and \eqref{a-6-019} over $k$ to show the global existence of helical weak solution $(u, P)$.




{\bf Part I: $k$-independent estimates of $P^k$.}

In this part, we always neglect the superscript $k$ in $(u^k\cdot\nabla)u^k$. Then, by a tedious computation with the helical properties in \eqref{a-2-002}-\eqref{a-2-003} and the incompressibility of $u$, one has
\begin{equation}\label{a-6-22}\begin{aligned}
    \nabla\cdot((u\cdot\nabla)u)=&\Delta f_1+\frac{1}{r}\partial_r f_2+(\partial_r\partial_3+\frac{1}{r}\partial_3)(\bpi_3(f_3))\\
   & +\partial_3 (\bpi_3(f_4))+\partial_3^2 (\bpi_3(f_5)),
    \end{aligned}
\end{equation}
with
\begin{equation}\label{a-6-23}\begin{cases}
    f_1=(u_1\cos\theta+u_2\sin\theta)^2,\\
    f_2=(u_1\cos\theta+u_2\sin\theta)^2-(u_1\sin\theta-u_2\cos\theta)^2,\\
    f_3=2(1+\frac{1}{r^2})u_3(u_1\cos\theta+u_2\sin\theta),\\
    f_4=\frac{2}{r^3}u_3(u_1\cos\theta+u_2\sin\theta),\\
    f_5=(1+\frac{1}{r^2}+\frac{1}{r^4})u_3^2-(1+\frac{1}{r^2})f_1,
\end{cases}
\end{equation}
where $f_i (1\leq i\leq 4)$ is smooth due to the analysis in Theorem \ref{lem-a6-02} and it derives from $u\cdot\boldsymbol{n}\bigl|_{\partial\D}=0$ that
\begin{equation}\label{a-6-024}
f_1=\partial_r f_1=f_3=f_4=0,~f_2=-(u_1^2+u_2^2).
\end{equation}

Deriving from \eqref{a-4-033c}, each $u^k=\boldsymbol{Bs}[\omega_3^k]$ satisfies the following uniform estimate independent on $k$, \emph{i.e.}, 
\begin{equation}\label{a-6-030}
\|\frac{1}{r}u\|_{L^{p^{*}(\D)}}\leq C\|\omega_3\|_{L^p\cap L^1(\D)}.
\end{equation}
This yields that
\begin{equation}\label{a-6-025}
\sum\limits_{i=1, 2, 3, 5}\|\frac{1}{r^2}f_i\|_{L^{\frac{p^*}{2}}(\D)}+\|f_4\|_{L^{\frac{p^*}{2}}(\D)}\leq C\|\omega_3\|_{L^p\cap L^1(\D)}^2.
\end{equation}
Here, without loss of generality, we can choose $1<p\leq \frac{4}{3}$. 

Combining \eqref{a-6-22} with the problem \eqref{a-6-017}, we set $P=P_1+P_2+P_3+\partial_3 P_4+\partial_3^2 P_5$, where $P_1=-f_1$ and $\tilde{P}=(P_2, P_3, P_4, P_5)$ satisfies
\begin{equation}\label{a-6-026}\begin{cases}
    -\Delta\tilde{P}=(\frac{1}{r}\partial_r f_2, (\partial_r+\frac{1}{r})(\bpi_3(f_3)), \bpi_3(f_4), \bpi_3(f_5)),\\
    \nabla \tilde{P}\cdot\boldsymbol{n}\bigl|_{\partial\D}=(-\frac{1}{\ell}(u_1^2+u_2^2), 0, 0, 0).
\end{cases}
\end{equation}

Set
\begin{equation*}\begin{cases}
    p_1=\boldsymbol{H}_{com}[\bpi_3(f_3)],~~p_2=\boldsymbol{L}[\frac{\bpi_3(f_5)}{r^2}],~~p_3=-2p_1+2\boldsymbol{L}[\partial_r p_1],\\
    p_4=\boldsymbol{H}_0[\frac{\bpi_3(f_5)}{r^2}-(4-\frac{2}{r})p_1+2\partial_r p_2].
    \end{cases}
\end{equation*}
Then it is obtained from Theorem \ref{lem-a5-10}, Theorem \ref{lem-a5-11}, \eqref{a-6-024}-\eqref{a-6-025} and \eqref{a-3-017} in Theorem \ref{lem-a3-1} that
\begin{equation}\label{a-6-027}
\sum\limits_{i=1}^{4}\|p_i\|_{W^{2, \frac{p^*}{2}}(\D)}\leq C\|\omega_3\|_{L^p\cap L^1(\D)}^2.
\end{equation}

In addition, according to the problem \eqref{a-6-026}, we set
\begin{equation}\label{a-6-028}\begin{cases}
    P_2=\boldsymbol{H}_{com}[f_2],~~P_4=\partial_3\boldsymbol{H}_0[\bpi_3(f_4)],\\
    P_3=\partial_3(rp_1-2\boldsymbol{H}_0[\partial_r p_1]+\boldsymbol{H}_0[\bpi_3(f_3)/r]),\\
    P_5=\partial_3^2((r-1)^2 p_2-(r-1)p_3+p_4).
\end{cases}
\end{equation}
A direct verification shows that $P=\sum\limits_{i=1}^{5}P_i$ is the unique solution of problem \eqref{a-6-017}. Furthermore, it yields from \eqref{a-6-025}, \eqref{a-6-027}-\eqref{a-6-028} and Theorem \ref{lem-a5-10}-Theorem \ref{lem-a5-11} that
\begin{equation}\label{a-6-029}
\|\frac{1}{r^{2.1}}P\|_{L^{\frac{p^*}{2}}(\D)}\leq C\|\omega_3\|_{L^p\cap L^1(\D)}^2,
\end{equation}
for $1<p\leq\frac{4}{3}$.

{\bf Part II: Taking limit.}

Since $(u^k\cdot\nabla) u^k=\nabla(u^k\otimes u^k), \nabla P^k\in L^{\infty}([0, +\infty); H_{loc}^{-1, \frac{p^*}{2}}(\D))$ (choose $1<p\leq \frac{4}{3}$) arrived from \eqref{a-6-030} and \eqref{a-6-029}, it is shown from the problem \eqref{a-6-016} that $\partial_t u^k\in L^{\infty}([0, +\infty); H_{loc}^{-1, \frac{p^*}{2}}(\D))$ and for any $R>\ell$ and any $v\in W_{0}^{1, \frac{p^*}{2}}(\D\cap B_R(0))$,
\begin{equation}\label{a-6-031}
|\langle\partial_t u^k, v\rangle|\leq C\|\omega_3\|_{L^p\cap L^1(\D)}^2\|r^2 \nabla v\|_{L^{\frac{p^*}{2}}(\D\cap B_R(0))}.
\end{equation}

Consequently, from \eqref{a-4-033b} in Theorem \ref{lem-a4-3} and \eqref{a-6-031}, $\{u^k, \partial_t u^k\}$ is uniformly bounded in 
\begin{equation*}
L^{\infty}([0, +\infty); W^{1, p}(\D\cap B_R(0)))\oplus L^{\infty}([0, +\infty); W^{-1, \frac{p^*}{2}}(\D\cap B_R(0))),
\end{equation*}
 for $1<p\leq \frac{4}{3}$. Due to $W^{1, p}(\D\cap B_R)\hookrightarrow\hookrightarrow L^2(\D\cap B_R(0)\hookrightarrow W^{-1, \frac{p^*}{2}}(\D\cap B_R(0))$ for $1<p\leq \frac{4}{3}$, by the Aubin-Lions compactness theorem, there exists a subsequence $\{u^{k_i}\}$ and $$u\in L^2([0, T]; L^2(\D\cap B_R(0)))$$ with $\|u^{k_i}-u\|_{L^2(\D\cap B_R(0))}\to 0$ as $k_i\to+\infty$. Then, we can take limit in \eqref{a-6-020} as $k_i\to+\infty$ and show that $u$ satisfies \eqref{a-2-007}.  Meanwhile, \eqref{a-2-008} also stands due to the incompressibility of $\{u^k\}$ and \eqref{a-6-030}. The pressure $P$ can be recovered via \eqref{a-6-019} and \eqref{a-6-029}. Finally, we complete the proof of Theorem \ref{lem-a2-06}.
    
\end{proof}

\section{Proof of existence and uniqueness with \texorpdfstring{$p=\infty$}: Theorem \ref{uniquess}}\label{a-vii}

This section will focus on the proof of Theorem \ref{uniquess}. Specifically, when the initial vorticity $\omega_0=\omega_{0,3}\boldsymbol{\xi}$ belongs to $L^1\cap L^{\infty}(\D)$, we easily establish the existence of strong solutions to problem \eqref{eu} similar to the same idea of Theorem \ref{lem-a2-06}. We only focus on the 
uniqueness of Yudovich type for simplicity. In addition, the uniqueness of solution to 3D incompressible Euler equations with helical symmetry in $\mathbb{R}^3$ and the simple-connected bounded domain had been proved in \cite{GZ} and \cite{ES}, respectively.

\subsection{\texorpdfstring{$L^2$}{L2} Estimate for the difference of the velocity fields}

Before we state the proof of Theorem \ref{uniquess}, we first introduce an important proposition, which tells us the difference of the velocity fields belongs to $L^2$ space under the assumption of Theorem \ref{uniquess}.

\begin{prop}\label{Esti_Diff_Vel}
    Define the velocity field $u_i=\Bs[\omega_{i,3}]+\gamma H(x), i=1,2,$ with the same prescribed constant $\gamma$ for the corresponding vorticity $\omega_i=\omega_{i,3}\boldsymbol{\xi}$ under the assumption that $\langle r\rangle \omega_{i,3}\in L^1\cap L^{\infty}(\D).$ Then for any a.e. $t$, it holds that
    \begin{equation}\label{c-00}
        \|u_1(t)-u_2(t)\|_{L^2(\D)}\leq C({\ell})\|\langle r\rangle (\omega_{1,3}-\omega_{2,3})\|_{L^1\cap L^{\infty}(\D)}.
    \end{equation}
\end{prop}
\begin{proof}
Due to the same constant $\gamma,$ we know that for any time $t$
$$u_1(t)-u_2(t)=\Bs[\omega_{1,3}-\omega_{2,3}].$$
For simplicity, we define $U:=u_1-u_2$ and $\Omega:=\omega_1-\omega_2$ with $\Omega_3=\omega_{1,3}-\omega_{2,3}.$

For the zero-mode of $U$ with respect to $x_3$ variable, recalling from \eqref{a-4-003-02}  that
\begin{equation}\label{C-01}
    \pi_0(U)=\frac{1}{4\pi^2}H(x)\iiint_{\D} \boldsymbol{1}_{r(x)\leq r(y)} \Omega_3(y)dy.
\end{equation}
Applying Minkowski inequality to \eqref{C-01} yields that
\begin{align}\label{c-02}
 \|\pi_0(U)\|_{L^2(\D)}&\leq \frac{1}{4\pi^2}\iiint_{\D}\|H(x) \boldsymbol{1}_{r(x)\leq r(y)}\|_{L^2(\D)} |\Omega_3(y)|dy \nonumber\\
   &\leq  C({\ell})\|r \Omega_3\|_{L^1(\D)},  
\end{align}
where we utilize the fact that
\begin{equation*}\label{c-03}
    \|H(x) \boldsymbol{1}_{r(x)\leq r(y)}\|_{L^2(\D)}= 2\pi(\int_{\ell}^{r(y)}(1+r^{-2})rdr)^{\frac12}\leq C({\ell}) r(y).
\end{equation*}
Also, for the non-zero mode $\bpi_3(U)$ of $U$ in the $x_3$-direction, the Poincar\'{e}  inequality and \eqref{a-2-009} show that
\begin{equation}\label{c-04}
    \|\pi_3(U)\|_{L^2(\D)}\leq \|\partial_3 U\|_{L^2(\D)}\leq C({\ell})\|\langle r\rangle \Omega_3\|_{L^{\infty}\cap L^1(\D)}.
\end{equation}
Therefore, according to \eqref{c-02} and \eqref{c-04}, we easily prove \eqref{c-00}.

\end{proof}
\subsection{Proof of Theorem \ref{uniquess}}
\begin{proof}
For any given $\omega_0=\omega_{0,3}\boldsymbol{\xi}$ with $\omega_{0,3}\in L^1\cap L^{\infty}(\D)$ and prescribed constant $\gamma_1$, there exists the velocity field $u_0=\Bs[\omega_{0,3}]+\gamma_1 H(x)$ for any finite $p$, as shown in Theorem \ref{lem-a4-3}. Furthermore, following the idea from Theorem \ref{lem-a2-06}, we easily prove the existence of solutions 
$$
u_i=\Bs[\omega_{i,3}]+\gamma_1 H(x)\ (i=1,2),
$$
satisfying estimates \eqref{d-011} and \eqref{d-021} 
with corresponding vorticity $\omega_{i}=\omega_{i,3}\boldsymbol{\xi}.$
Under the assumption that $\langle r\rangle \omega_{0,3}\in L^1\cap L^{\infty}(\D),$ which in turn implies that $\omega_0\in L^1\cap L^{\infty}(\D)$. 
In addition, for any $T>0$, we already have
\begin{equation}\label{e-02}
\|\omega_i\|_{L^1\cap L^p(\D)}\leq C \|\omega_0\|_{L^1\cap L^{p}(\D)}\leq C(T)\|\omega_0\|_{L^1\cap L^{\infty}(\D)},~~t\in [0, T]
\end{equation}
for finite $p$. Now we  will verify \eqref{e-02} with the endpoint case $p=\infty$.

Indeed, $\omega_i=\omega_3\boldsymbol{\xi}$, where $\omega_{i,3}$ satisfies the transport equation 
\begin{equation}\label{e-03}
    \partial_t \omega_{i,3}+(u_i\cdot \nabla) \omega_{i,3}=0
\end{equation}
with the same initial data $\omega_{0,3}.$ By means of \eqref{a-2-009} with $p=4$ and Sobolev embedding inequality \eqref{a-3-1141} in Lemma \ref{lem-a3-100}, we know that 
\begin{equation}\label{e-04}\begin{aligned}
    \|u_i\|_{L^{\infty}(0,T;L^{\infty}(\D))} \leq& C(\ell)\|u_i\|_{L^{\infty}(0,T;W^{1,4}(\D))}\\
    \leq& C(T, \ell)\|\omega_i\|_{L^{\infty}(0,T;L^4 \cap L^1(\D))}\leq C(T, \ell)\|\omega_0\|_{L^1\cap L^{\infty}(\D)}.
    \end{aligned}
\end{equation}
With the help of Lemma \ref{lem-a2-2} and \eqref{e-03}, vorticity $\omega_i$ satisfies
\begin{equation*}
  \partial_t\omega_i+(u_i\cdot\nabla)\omega_i=\omega_{i,3} (u_{i,2},-u_{i,1},0)^{\top}.  
\end{equation*}
Direct computation tells us that
$$
\|\omega_i\|_{L^{\infty}(0,T;L^{\infty}(\D))}\leq C(T, \ell)\|\omega_0\|_{L^{\infty}(\D)}e^{T(1+\|u_i\|_{L^{\infty}(0,T;L^{\infty})(\D)})}.
$$

Utilizing Proposition \ref{Esti_Diff_Vel}, we easily know that the difference of the velocity fields 
$$U:=u_1-u_2=\Bs[\omega_{1, 3}-\omega_{2, 3}]$$ belongs to $L^2(\D)$ with 
\begin{equation*}\label{e-01}
    \|U\|_{L^2(\D)}\leq C({T, \ell}) \|\omega_1-\omega_2\|_{L^1\cap L^{\infty}(\D)}~~(0\leq t\leq T),
\end{equation*}
for any $T>0$.

Finally, we will prove that $U\equiv 0,$ i.e., $u_1\equiv u_2.$

First we know that $(U,P)$ satsify that
\begin{equation}\label{e-05}
\begin{cases}
  \partial_t U++
    (u_1\cdot \nabla) U+(U\cdot \nabla) u_2+\nabla P=0,\\
    {\rm div} U=0,\\
    U\cdot n=0 \hbox{\ on\ }\partial \D
\end{cases}
\end{equation}
with initial data $U(0)=0$, where $P:=p_1-p_2,$ and $p_i$ is the corresponding pressure of the velocity fields $u_i, (i=1,2)$ for incompressible Euler equations.

Multiplying $U$ with the momentum equation of \eqref{e-05} and integrating the results in $\D$, we obtain that
\begin{equation*}
   \frac12 \frac{d}{dt}\|U\|_{L^2}^2=-\int_{\D} (U\cdot \nabla)u_2\cdot U dx,
\end{equation*}
i.e.,
\begin{equation*}\begin{aligned}
\frac{d}{dt}\|U\|_{L^2}^2 &\leq 2\|\nabla u_2\|_{L^p(\D)}\|U\|_{L^{\frac{2p}{p-1}}(\D)}\nonumber\\
    &\leq C(T, \ell)p\|\omega_2\|_{L^p(\D)}\|U\|_{L^{\frac{2p}{p-1}}(\D)}\\
    &\leq C(T, \ell)p\|\omega_2\|_{L^p(\D)}\|U\|_{L^2(\D)}^{2(1-\frac 1p)}\|U\|_{L^{\infty}(\D)}^{\frac 2p},\nonumber
\end{aligned}
\end{equation*}
where we use \eqref{a-2-010} for $\gamma=0$ due to Proposition \ref{prop6} and the interpolation inequality.
Moreover, it follows from \eqref{e-02} and \eqref{e-04} that
\begin{equation*}\label{e-06}
    \frac{d}{dt}E(t)^{\frac 1p}\leq C(T, \ell)M^{1+\frac 2p},~E(0)=0,
\end{equation*}
where we define $E(t):=\|U\|_{L^2}^2$ and $M:=\|\omega_0\|_{L^1\cap L^{\infty}(\D)}$. This implies that
\begin{equation*}
    E(t)\leq M^2(C(T, \ell)Mt)^p.
\end{equation*}
We take time $t_0=\frac{1}{2C(T, \ell)M},$ and when $t\in (0,t_0),$ we know that $
E(t)\equiv 0$ by letting $p\rightarrow \infty$. After finite times $[\frac{T}{t_0}]+1,$ it holds that $E(t)\equiv 0$ for all $t\in (0,T),$ which completes the proof of Theorem \ref{uniquess}.
\end{proof}

\appendix

\section{Modified Bessel functions}\label{a-B}

In this Appendix, we quote some useful properties about the modified Bessel functions $I_{\nu}(z)$ and $K_{\nu}(z)$ associated with the equation \eqref{a-2-101}:

\begin{lem}\label{lem-a2-10}  {\it Denoting $I_{\nu}(z)$ and $K_{\nu}(z)$ as the modified Bessel functions of the first and the second kind of order $\nu$ satisfying equation \eqref{a-2-101}, then we have:
\begin{enumerate}
    \item $I_0'(z)=I_1(z),~~K_0'(z)=-K_1(z)$;

    For $\nu\geq 1$, $I_{\nu}'(z)=I_{\nu+1}(z)+\frac{\nu}{z}I_{\nu}(z),~~K_{\nu}'(z)=-K_{\nu-1}(z)-\frac{\nu}{z}K_{\nu}(z)$.

    \item $K_{\nu-1}(z)-K_{\nu+1}(z)=-\frac{2\nu}{z}K_{\nu}(z)$;

    \item The Wronskian determinant $W\{K_{\nu}(z), I_{\nu}(z)\}=I_{\nu}'(z)K_{\nu}(z)-I_{\nu}(z)K_{\nu}'(z)=\frac{1}{z}$.

    \item For any $z>0$, $0<I_0(z)\leq e^z$,~~$0<K_0(z)\leq \frac{\sqrt{\pi}e^{-z}}{\sqrt{2z}}$;


    If $\nu>\frac{1}{2}$ is bounded and $z\geq 1$, then $0<I_{\nu}(z)\leq C_{\nu}\frac{e^z}{\sqrt{2\pi z}}$,~~$0<K_{\nu}(z)\leq C_{\nu}\frac{\sqrt{\pi}e^{-z}}{\sqrt{2z}}$.

    \item $0<I_{\nu+1}(z)<I_{\nu}(z),~~0<K_{\nu}(z)<K_{\nu+1}(z),~~\nu\geq 0,~z>0$.

 \item If $\nu$ is fixed and $|z|$ is large, then
 
 $I_{\nu}(z)\sim \frac{e^z}{\sqrt{2\pi z}},~~K_{\nu}(z)\sim \sqrt{\frac{\pi}{2z}}e^{-z}~~\text{as}~~|\arg z|<\frac{\pi}{2}$.

    \item The following properties hold true as $\nu\to +\infty$:

  $I_{\nu}(\nu z)\sim \frac{1}{\sqrt{2\pi\nu}}\frac{e^{\nu \eta}}{(1+z^2)^{\frac{1}{4}}},~~K_{\nu}(\nu z)\sim \sqrt{\frac{\pi}{2\nu}}\frac{e^{-\nu \eta}}{(1+z^2)^{\frac{1}{4}}}$,

%
where $\eta=\sqrt{1+z^2}+\ln\frac{z}{1+\sqrt{1+z^2}}$.  Moreover, as $\nu\to +\infty$, these expansion are uniform with respect to the variable $z$ in the sector $|\arg z|\leq \frac{1}{2\pi}-\varepsilon$, where $\epsilon$ is an arbitrarily small positive number.
\end{enumerate}
}    
\end{lem}

\begin{proof} One can see \cite{AS} and \cite{WG} for references. Further details are shown in Lemma 2.1 in \cite{LYZ} and Lemma 2.3 in \cite{LXY}.
\end{proof}

\section{Detailed computation}\label{a-A}

This Appendix is to determine the constant $d_{*}^{\dagger}$ in \eqref{a-4-018} and \eqref{a-4-041}, which satisfy:

\begin{lem}\label{lem-a-A1} {\it  Under the notations in \eqref{a-4-006}-\eqref{a-4-007}, it derives from \eqref{a-4-012}, \eqref{a-4-016}-\eqref{a-4-018} and ii) in Lemma \ref{lem-a2-10} that
{\small\begin{align}
    d_{1n0}(\ell)&=\frac{1}{2}K_1(n\ell)(c_{31, n1}^{22}-c_{32, n1}^{21}),\nonumber\\
    d_{1n1}^{1}(\ell)&=-c_{32, n0}^{2} K_0(n\ell)+\frac{1}{2}K_2(n\ell)(c_{31, n2}^{22}-c_{32, n2}^{21}),\nonumber\\
    d_{1n1}^{2}(\ell)&= c_{31, n0}^{2} K_0(n\ell)-\frac{1}{2}K_2(n\ell)(c_{31, n2}^{21}+c_{32, n2}^{22}),\label{a-A-001}\\
    d_{1nm}^{1}(\ell)&=-\frac{1}{2}K_{m-1}(n\ell)(c_{31, n m-1}^{22}+c_{32, n m-1}^{21})+\frac{1}{2}K_{m+1}(n\ell)(c_{31, n m+1}^{22}-c_{32, n m+1}^{21}),\nonumber\\
    d_{1nm}^{2}(\ell)&=\frac{1}{2}K_{m-1}(n\ell)(c_{31, n m-1}^{21}-c_{32, n m-1}^{22})-\frac{1}{2}K_{m+1}(n\ell)(c_{31, nm+1}^{21}+c_{32, n m+1}^{22}),\nonumber
    \end{align}}
and
{\small\begin{align}
    d_{2n0}&=-\frac{n}{2}(c_{31, n1}^{11}+c_{32, n1}^{12})K_0(n\ell),\nonumber\\
    d_{2n1}^{1}&=-n(c_{31, n0}^{1}+\frac{1}{2}(c_{31, n2}^{11}+c_{32, n2}^{12}))K_1(n\ell)+d_{2n1}^{1*},\nonumber\\
    d_{2n1}^{2}&=-n(c_{32, n0}^{1}+\frac{1}{2}(c_{31, n2}^{12}-c_{32, n2}^{11}))K_1(n\ell)+d_{2n1}^{2*},\label{a-A-003}\\
    d_{2nm}^{1}&=-\frac{n}{2}((c_{31, n m-1}^{11}-c_{32, n m-1}^{12})+(c_{31, n m+1}^{11}+c_{32, n m+1}^{12}))K_{m}(n\ell)+d_{2nm}^{1*},\nonumber\\
    d_{2nm}^{2}&=-\frac{n}{2}((c_{31, n m-1}^{12}+c_{32, n m-1}^{11})+(c_{31, n m+1}^{12}-c_{32, n m+1}^{11}))K_{m}(n\ell)+d_{2nm}^{2*},\nonumber
    \end{align}}
and
{\small\begin{align}
    d_{3n0}&=-\frac{1}{2}(c_{31,n1}^{12}-c_{32, n1}^{11})K_1(n\ell),\nonumber\\
    d_{3n1}^{1}&= c_{32, n0}^{1} K_0(n\ell)-\frac{1}{2}(c_{31, n2}^{12}-c_{32, n2}^{11})K_2(n\ell),\nonumber\\
    d_{3n1}^{2}&=- c_{31, n0}^{1} K_0(n\ell)+\frac{1}{2}(c_{31, n2}^{11}+c_{32, n2}^{12})K_2(n\ell),\label{a-A-004}\\
    d_{3nm}^{1}&=\frac{1}{2}(c_{31, n m-1}^{12}+c_{32, n m-1}^{11})K_{m-1}(n\ell)-\frac{1}{2}(c_{31, n m+1}^{12}-c_{32, n m+1}^{11})K_{m+1}(n\ell),\nonumber\\
    d_{3nm}^{2}&=-\frac{1}{2}(c_{31, n m-1}^{11}-c_{32, n m-1}^{12})K_{m-1}(n\ell)+\frac{1}{2}(c_{31, n m+1}^{11}+c_{32, n m+1}^{12})K_{m+1}(n\ell),\nonumber
    \end{align}}
and 
{\small\begin{align}
     d_{4n0}&=-\frac{n}{2}(c_{31, n1}^{21}+c_{32, n1}^{22})K_0(n\ell),\nonumber\\
    d_{4n1}^{1}&=-\frac{n}{2}(2c_{31, n0}^{2}+(c_{31, n2}^{21}+c_{32, n2}^{22}))K_1(n\ell)+d_{4n1}^{1*},\nonumber\\
    d_{4n1}^{2}&=-\frac{n}{2}(2c_{32, n0}^{2}+(c_{31, n2}^{22}-c_{32, n2}^{21}))K_1(n\ell)+d_{4n1}^{2*},\label{a-A-006}\\
    d_{4nm}^{1}&=-\frac{n}{2}((c_{31, n m-1}^{21}-c_{32, n m-1}^{22})+(c_{31, n m+1}^{21}+c_{32, n m+1}^{22}))K_{m}(n\ell)+d_{4nm}^{1*},\nonumber\\
    d_{4nm}^{2}&=-\frac{n}{2}((c_{31, n m-1}^{22}+c_{32, n m-1}^{21})+(c_{31, n m+1}^{22}-c_{32, n m+1}^{21}))K_{m}(n\ell)+d_{4nm}^{2*},\nonumber
    \end{align}}
where
\begin{equation*}\begin{cases}
    d_{2n1}^{1*}=-\sum\limits_{\mu=\pm 1}\frac{\mu 2^{|\mu-1|/2}}{2\ell K_{1+\mu}(n\ell)}\int_{\ell}^{+\infty}s^2\bpi_{3, n1}^{12}(\omega_3)(s)K_{1+\mu}(ns)ds,\\
    d_{2n1}^{2*}=\sum\limits_{\mu=\pm 1}\frac{\mu 2^{|\mu-1|/2}}{2\ell K_{1+\mu}(n\ell)}\int_{\ell}^{+\infty}s^2\bpi_{3, n1}^{11}(\omega_3)(s)K_{1+\mu}(ns)ds,\\
    d_{2nm}^{1*}=-\sum\limits_{\mu=\pm 1}\frac{\mu}{2\ell K_{m+\mu}(n\ell)}\int_{\ell}^{+\infty}s^2\bpi_{3, n m}^{12}(\omega_3)(s)K_{m+\mu}(ns)ds,\\
    d_{2nm}^{2*}=\sum\limits_{\mu=\pm 1}\frac{\mu}{2\ell K_{m+\mu}(n\ell)}\int_{\ell}^{+\infty}s^2 \bpi_{3, n m}^{11}(\omega_3)(s)K_{m+\mu}(ns)ds,
\end{cases}
\end{equation*}
and
\begin{equation*}\begin{cases}
     d_{4n1}^{1*}=-\sum\limits_{\mu=\pm 1}\frac{\mu 2^{|\mu-1|/2}}{2\ell K_{1+\mu}(n\ell)}\int_{\ell}^{+\infty}s^2\bpi_{3, n1}^{22}(\omega_3)(s)K_{1+\mu}(ns)ds,\\
    d_{4n1}^{2*}=-\sum\limits_{\mu=\pm 1}\frac{\mu 2^{|\mu-1|/2}}{2\ell K_{1+\mu}(n\ell)}\int_{\ell}^{+\infty}s^2\bpi_{3, n1}^{21}(\omega_3)(s)K_{1+\mu}(ns)ds,\\
    d_{4nm}^{1*}=-\sum\limits_{\mu=\pm 1}\frac{\mu}{2\ell K_{m+\mu}}\int_{\ell}^{+\infty}s^2\bpi_{3, n m}^{22}(\omega_3)(s)K_{m+\mu}(ns)ds,\\
    d_{4nm}^{2*}=\sum\limits_{\mu=\pm 1}\frac{\mu}{2\ell K_{m+\mu}(n\ell)}\int_{\ell}^{+\infty}s^2 \bpi_{3, n m}^{21}(\omega_3)(s)K_{m+\mu}(ns)ds.
\end{cases}
\end{equation*}

}
\end{lem}

\begin{proof} The proof process is the same as in the coming Lemma \ref{lem-a-A2} and we neglect the details here.
\end{proof}

\begin{lem}\label{lem-a-A2} {\it  Under the notations in \eqref{a-4-006}-\eqref{a-4-007}, it derives from \eqref{a-4-012}, \eqref{a-4-039} and \eqref{a-4-041} and ii) in Lemma \ref{lem-a2-10} that
{\small\begin{align}
    d_{5n0}(\ell)&=\frac{n}{2}(c_{31, n1}^{12}-c_{32, n1}^{11})K_0(n\ell)-\frac{n\ell}{2}(c_{31, n1}^{21}+c_{32, n1}^{22}+2c_{33, n0}^{1})K_1(n\ell)\nonumber\\
    &+\frac{1}{K_0(n\ell)}\int_{\ell}^{+\infty}s\bpi_{3, n0}^{1}(\omega_3)(s)K_0(ns)ds-\frac{1}{2K_1(n\ell)}\int_{\ell}^{+\infty}s^2\bpi_{3, n0} ^{1}(\omega_3)(s)K_1(ns)ds,\nonumber\\
    d_{5n1}^1(\ell)&=- \frac{n\ell}{2} (2c_{31, n0}^{2}+c_{33, n1}^{11})K_0(n\ell)+\frac{n}{2}(c_{31, n2}^{12}-c_{32, n2}^{11}-2c_{32, n0}^1) K_1(n\ell)\nonumber\\
    &-\frac{n\ell}{2}(c_{31, n2}^{21}+c_{32, n2}^{22}+c_{33, n1}^{11})K_2(n\ell)\nonumber\\
    & -\sum\limits_{\mu=\pm 1}\frac{2^{|\mu-1|/2}}{2\ell K_{1+\mu}(n\ell)}\int_{\ell}^{+\infty}s^2\bpi_{3, n1}^{11}(\omega_3)(s)K_{1+\mu}(ns)ds+\frac{1}{K_1(n\ell)}\int_{\ell}^{+\infty}s\bpi_{3, n1}^{11}(\omega_3)(s)K_1(ns)ds,\nonumber\\
    d_{5n1}^{2}(\ell)&=-\frac{n\ell}{2} (2c_{32, n0}^{2}+c_{33, n1}^{12})K_0(n\ell)-c_{33, n1}^{12} K_1(n\ell)+\frac{n}{2}(2c_{31, n0}^1-(c_{31, n2}^{11}+c_{32, n2}^{12}))K_1(n\ell)\nonumber\\
    &-\frac{n\ell}{2}(c_{33, n1}^{12}+(c_{31, n2}^{22}-c_{32, n2}^{12})K_2(n\ell)\nonumber\\
    &-\sum\limits_{\pm=1}\frac{2^{|\mu-1|/2}}{2\ell K_{1+\mu}(n\ell)}\int_{\ell}^{+\infty}s^2\bpi_{3, n1}^{12}(\omega_3)(s)K_{1+\mu}(ns)ds+\frac{1}{K_1(n\ell)}\int_{\ell}^{+\infty}s\bpi_{3, n1}^{12}(\omega_3)(s)K_1(ns)ds,\nonumber\\
    d_{5nm}^1&=-\frac{n\ell}{2} (c_{33, nm}^{11}+(c_{31, nm-1}^{21}-c_{32, nm-1}^{22}))K_{m-1}(n\ell)\nonumber\\
    &-\frac{n}{2}((c_{31, n m-1}^{12}+c_{32, n m-1}^{11})-(c_{31, n m+1}^{12}-c_{32, n m+1}^{11}))K_{m}(n\ell)\nonumber\\
    &-\frac{n\ell}{2}(c_{33, nm}^{11}+(c_{31, n m+1}^{21}+c_{32, n m+1}^{22}))K_{m+1}(n\ell)\nonumber\\
    &+\frac{1}{K_{m}(n\ell)}\int_{\ell}^{+\infty}s\bpi_{3, nm}^{11}(\omega_3)(s)K_m(ns)ds\nonumber\\
    &-\sum\limits_{\mu=\pm 1}\frac{1}{2\ell K_{m+\mu}(n\ell)}\int_{\ell}^{+\infty}s^2\bpi_{3, nm}^{11}(\omega_3)(s)K_{m+\mu}(ns)ds,\label{a-A-002}\\
    d_{5nm}^{2}&=-\frac{n\ell}{2} (c_{33, nm}^{12}+(c_{31, n m-1}^{22}+c_{32, n m-1}^{21}))K_{m-1}(n\ell)\nonumber\\
    &+\frac{n}{2}((c_{31, n m-1}^{11}-c_{32, n m-1}^{12})-(c_{31, nm+1}^{11}+c_{32, nm+1}^{12}))K_{m}(n\ell)\nonumber\\
    &-\frac{n\ell}{2}(c_{33, nm}^{12}+(c_{31, n m+1}^{22}-c_{32, n m+1}^{21}))K_{m+1}(n\ell)\nonumber\\
    &-\frac{1}{K_m(n\ell)}\int_{\ell}^{+\infty}s\bpi_{3, nm}^{12}(\omega_3)(s)K_m(ns)ds\nonumber\\
    & +\sum\limits_{\mu=\pm 1}\frac{1}{2\ell K_{m+\mu}(n\ell)}\int_{\ell}^{+\infty}s^2\bpi_{3, nm}^{12}(\omega_3)(s)K_{m+\mu}(ns)ds.\nonumber
\end{align}}
and
{\small\begin{align}
     d_{6n0}&=\frac{n\ell}{2} (c_{31, n1}^{22}-c_{32, n1}^{21}))K_0(n\ell)+\frac{n\ell}{2}(c_{31, n1}^{11}+c_{32, n1}^{12}-2c_{33, n0}^{2})K_1(n\ell)\nonumber\\
     &+\frac{1}{K_0(n\ell)}\int_{\ell}^{+\infty}s\bpi_{3, n0}^{2}(\omega_3)(s)K_0(ns)ds-\frac{1}{2\ell K_2(n\ell)}\int_{\ell}^{+\infty}s^2\bpi_{3, n0}^{2}(\omega_3)(s)K_2(ns)ds,\nonumber\\
    d_{6n1}^{1}&=\frac{n\ell}{2}(2c_{31, n0}^{1}-c_{33, n1}^{21})K_0(n\ell)+\frac{n}{2}((c_{31, n2}^{22}-c_{32, n2}^{21})-2c_{32, n0}^2)K_1(n\ell)\nonumber\\
    &+\frac{n\ell}{2}((c_{31, n2}^{11}+c_{32, n2}^{12})-c_{33, n1}^{21})K_2(n\ell)-\sum\limits_{\mu=\pm 1}\frac{2^{|\mu-1|/2}}{2\ell K_{1+\mu}(n\ell)}\int_{\ell}^{+\infty}s^2\bpi_{3, n1}^{21}(\omega_3)(s)K_{1+\mu}(ns)ds\nonumber\\
    &+\frac{1}{ K_1(n\ell)}\int_{\ell}^{+\infty}s\bpi_{3, n1}^{21}(\omega_3)(s)K_1(ns)ds,\nonumber\\
    d_{6n1}^{2}&=\frac{n\ell}{2}(2c_{32, n0}^{1}-c_{33, n1}^{22})K_0(n\ell)-\frac{n}{2}((c_{31, n2}^{21}+c_{32, n2}^{22})-2c_{31, n0}^2)K_1(n\ell)\nonumber\\
    &+\frac{n\ell}{2}((c_{31, n2}^{12}-c_{32, n2}^{11})-c_{33, n1}^{22})K_2(n\ell)-\sum\limits_{\mu=\pm 1}\frac{2^{|\mu-1|/2}}{2\ell K_{1+\mu}(n\ell)}\int_{\ell}^{+\infty}s^2\bpi_{3, n1}^{22}(\omega_3)(s)K_{1+\mu}(ns)ds\nonumber\\
    &+\frac{1}{K_1(n\ell)}\int_{\ell}^{+\infty}s\bpi_{3, n1}^{22}(\omega_3)(s)K_1(ns)ds,\label{a-A-005}\\
    d_{6nm}^{1}&=\frac{n\ell}{2} ((c_{31, n m-1}^{11}-c_{32, nm-1}^{12})-c_{33, nm}^{21})K_{m-1}(n\ell)\nonumber\\
    &-\frac{n}{2}((c_{31, n m-1}^{22}+c_{32, n m-1}^{21})-(c_{31, n m+1}^{22}-c_{32, n m+1}^{21}))K_{m}(n\ell)\nonumber\\
    & +\frac{n\ell}{2}(c_{31, n m+1}^{11}+c_{32, nm+1}^{12})-c_{33, n,m}^{21})K_{m+1}(n\ell)+\frac{1}{K_{m}(n\ell)}\int_{\ell}^{+\infty}s\bpi_{3, nm}^{21}(\omega_3)(s)K_m(ns)ds\nonumber\\
    & -\sum\limits_{\mu=\pm 1}\frac{1}{2\ell K_{m+\mu}(n\ell)}\int_{\ell}^{+\infty}s^2\bpi_{3, n m}^{21}(\omega_3)(s)K_{m+\mu}(ns)ds,\nonumber\\
    d_{6nm}^{2}&=\frac{n \ell}{2}((c_{31, n m-1}^{12}+c_{32, n m-1}^{11})-c_{33, nm}^{22})K_{m-1}(n\ell)\nonumber\\
    &+\frac{n}{2}((c_{31, n m-1}^{21}-c_{32, n m-1}^{22})-(c_{31, n m+1}^{21}+c_{32, nm+1}^{22}))K_{m}(n\ell)\nonumber\\
    & +\frac{n\ell}{2}((c_{31, n m+1}^{12}-c_{32, n m+1}^{11})-c_{33, nm}^{22})K_{m+1}(n\ell)+\frac{1}{K_m(n\ell)}\int_{\ell}^{+\infty}s\bpi_{3, nm}^{22}(\omega_3)(s)K_m(ns)ds\nonumber\\
    & -\sum\limits_{\mu=\pm 1}\frac{1}{2\ell K_{m+\mu}(n\ell)}\int_{\ell}^{+\infty}s^2 \bpi_{3, n m}^{22}(\omega_3)(s)K_{m+\mu}(ns)ds,\nonumber
\end{align}}
}
\end{lem}

\begin{proof} We just derive the form of $d_{6nm}^{1}$, one of the most tedious terms. With the expressions in \eqref{a-4-007} and \eqref{a-4-041}, it yields from $D_{6n}(x')$ in \eqref{a-4-039} and i) in Lemma \ref{lem-a2-10} that
{\small\begin{align}
    &d_{6nm}^{1}\nonumber\\
    =&n\ell(\frac{1}{n\ell K_m(n\ell)}\int_{\ell}^{+\infty}s\bpi_{3, nm}^{21}(\omega_3)(s)K_{m}(ns)ds-c_{33, nm}^{21}(K_{m-1}(n\ell)+\frac{m}{n\ell}K_{m}(n\ell)))\nonumber\\
    &+\frac{n}{2}(\frac{1}{n\ell K_{m-1}(n\ell)}\int_{\ell}^{+\infty}s\bpi_{3, n m-1}^{21}(\omega_2)(s)K_{m-1}(ns)ds-c_{32, n m-1}^{21}(K_{m-2}(n\ell)+\frac{m-1}{n\ell}K_{m-1}(n\ell)))\nonumber\\
    &+\frac{n}{2}(\frac{1}{n\ell K_{m+1}(n\ell)}\int_{\ell}^{+\infty}s\bpi_{3, n m+1}^{21}(\omega_2)(s)K_{m+1}(ns)ds-c_{32, n m+1}^{21}(K_{m}(n\ell)+\frac{m+1}{n\ell}K_{m+1}(n\ell)))\nonumber\\
    &+\frac{1}{2\ell}(-(m-1)c_{32, n m-1}^{21}K_{m-1}(n\ell)+(m+1)c_{32, n m+1}^{21}K_{m+1}(n\ell))\nonumber\\
    &+\frac{n}{2}(\frac{1}{n\ell K_{m-1}(n\ell)}\int_{\ell}^{+\infty}s\bpi_{3, n m-1}^{22}(\omega_1)(s)K_{m-1}(ns)ds-c_{31, n m-1}^{22}(K_{m-2}(n\ell)+\frac{m-1}{n\ell}K_{m-1}(n\ell)))\nonumber\\
    &-\frac{n}{2}(\frac{1}{n\ell K_{m+1}(n\ell)}\int_{\ell}^{+\infty}s\bpi_{3, n m+1}^{22}(\omega_1)(s)K_{m+1}(ns)ds-c_{31, n m+1}^{22}(K_{m}(n\ell)+\frac{m+1}{n\ell}K_{m+1}(n\ell)))\nonumber\\
    &-\frac{1}{2\ell}((m-1)c_{31, n m-1}^{22}K_{m-1}(n\ell)+(m+1)c_{31, n m+1}^{22}K_{m+1}(n\ell))\nonumber\\
    &+\frac{n\ell}{2}(-c_{32, n m-1}^{12}K_{m-1}(n\ell)+c_{32, n m+1}^{12}K_{m+1}(n\ell))\nonumber\\
    &+\frac{n\ell}{2}(c_{31, n m-1}^{11}K_{m-1}(n\ell)+c_{31, n m+1}^{11}K_{m+1}(n\ell))\nonumber
\end{align}}
Combining this with ii) in Lemma \ref{lem-a2-10} and $\omega=\boldsymbol{\xi}\omega_3$ arrives at the expression of $d_{6nm}^{1}$ in \eqref{a-A-005}. Finally, we finish the proof of Lemma \ref{lem-a-A2}.
\end{proof}


\end{document}